\documentclass[a4paper,UKenglish,cleveref,autoref,numberwithinsect,thm-restate,nolineno]{lipics-v2021-new}

\hideLIPIcs
\usepackage{mathtools}

\usepackage{todonotes}

\usepackage{tikz}

\title{Turning Codes of Spanning Paths in Point Sets}
\titlerunning{Turning Codes of Spanning Paths}

\author{Todor Anti\'{c}}{Department of Applied Mathematics, Faculty of Mathematics and Physics, Charles University, Prague, Czech Republic}{todor@kam.mff.cuni.cz}{https://orcid.org/0009-0008-6521-7987}{Research supported by Grant Agency of Charles University (GAUK) grant
No. 302226 and Czech Science Foundation grant No. GAČR 23-04949X.}

\author{Mahmoud Elashmawi}{Freie Universit\"at Berlin}{m.elashmawi@fu-berlin.de}{https://orcid.org/0009-0001-0482-9508}{}

\author{Jelena Gli\v{s}i\'{c}}{Department of Applied Mathematics, Faculty of Mathematics and Physics, Charles University, Prague, Czech Republic}{glisic@kam.mff.cuni.cz}{https://orcid.org/0009-0002-0792-3070}{Research supported by Grant Agency of Charles University (GAUK) grant
No. 450526 and Czech Science Foundation grant No. GAČR 23-04949X.}

\author{Morteza Saghafian}{IST Austria (Institute of Science and Technology Austria), Kloster\-neu\-burg, Austria}{morteza.saghafian@ist.ac.at}{https://orcid.org/0000-0002-4201-5775}{}

\author{Josef Tkadlec}{Computer Science Institute, Charles University, Prague, Czech Republic}{josef.tkadlec@iuuk.mff.cuni.cz}{https://orcid.org/0000-0002-1097-9684}{Research supported by GAČR grant 25-17377S and Charles Univ. projects PRIMUS 24/SCI/012 and UNCE 24/SCI/008.}

\author{Carola Wenk}{Tulane University, New Orleans, LA, USA}{cwenk@tulane.edu}{https://orcid.org/0000-0001-9275-5336}{Research supported by National Science Foundation grant CCF-2107434.}

\authorrunning{Anti\'{c}, Elashmawi, Gli\v{s}i\'{c}, Saghafian, Tkadlec, and Wenk}
\Copyright{Todor Anti\'{c}, Mahmoud Elashmawi, Jelena Gli\v{s}i\'{c}, Morteza Saghafian, Josef Tkadlec, and Carola Wenk}



\EventEditors{John Q. Open and Joan R. Access}
\EventNoEds{2}
\EventLongTitle{42nd Conference on Very Important Topics (CVIT 2016)}
\EventShortTitle{CVIT 2016}
\EventAcronym{CVIT}
\EventYear{2016}
\EventDate{December 24--27, 2016}
\EventLocation{Little Whinging, United Kingdom}
\EventLogo{}
\SeriesVolume{42}
\ArticleNo{23}

\DeclareMathOperator{\CH}{CH}

\begin{document}
\linenumbers
\nolinenumbers
\maketitle
\begin{abstract}
Let $S$ be a set of $n$ points in general position in the plane and let $P=(s_{\pi_1},s_{\pi_2},\dots,s_{\pi_n})$ be a (not necessarily plane) spanning path on $S$ for some permutation $\pi$ on $\{1,\dots,n\}$. When walking along $P$ starting from $s_{\pi_1}$, at each internal vertex of $P$ we make a turn, either to the left or to the right. Recording these $n-2$ turns gives us a \emph{turning code} $w\in\{L,R\}^{n-2}$ of $P$. We study some combinatorial properties of paths with a prescribed turning code.
First, we seek to enumerate the spanning paths with a common turning code $w$,
and we study which codes appear as turning codes most and least frequently.
In particular, we show that for any choice of $S$, every code $w\in \{L,R\}^{n-2}$ appears as the turning code of at most $O(n!/1.508^n)$ spanning paths on $S$ and that the code $LL\dots L$ appears as the turning code of at least $n!/(6+o(1))^n$ spanning paths on $S$.
We then turn to covering and decomposition problems, asking whether the edges of the complete geometric graph on $S$ can be covered or partitioned into spanning paths with a common prescribed turning code.
In particular, we show that given any $S$ and any code $w\in\{L,R\}^{n-2}$, the edges of  the complete geometric graph $K_n[S]$ can be covered by a union of spanning paths all of which have turning code $w$.
\end{abstract}

\section{Introduction}\label{sec:intro}

Let $S$ be a set of $n\ge 3$ points in the plane in general position, that is, no three points of $S$ are collinear. For a permutation $\pi$ on $\{1,\dots,n\}$, a \emph{spanning  path} on $S$ is an ordering $P=(s_{\pi_1},\ldots,s_{\pi_n})$ of its points, represented geometrically by the straight-line segments $s_{\pi_1}s_{\pi_2},\ldots,s_{\pi_{n-1}}s_{\pi_n}$. We regard the two orientations of a path as distinct. A spanning path is \emph{plane} if no two nonconsecutive edges intersect. We write $K_n[S]$ for the complete geometric graph on $S$, whose edges are all segments determined by pairs of points of $S$.

Spanning paths have been investigated extensively in discrete and computational geometry and graph drawing literature. We briefly discuss some questions that we consider particularly interesting, some of which will be relevant for the results that we present in this paper. 

Enumeration of plane structures on point sets is a classical topic in discrete geometry; and spanning paths (together with cycles and triangulations) are among the most heavily studied objects in this direction.
The number of plane spanning paths (and most, but not all, other commonly studied graphs) 
is minimized when the points are in convex position \cite{Aichholzerenumeration}. It is a simple exercise to show that in this case there are exactly $n 2^{n-3}$ (undirected) plane spanning paths. On the other side, it is known that a set of $n$ points in general position contains at most $O(90^n)$ plane spanning paths \cite{Sharir2011} and there are sets containing $\Omega(4.64^n)$ plane spanning paths \cite{Garca2000}. These bounds are still very far apart, and closing them remains an important open problem. 

Another related question is finding as many (plane) spanning paths as possible so that the resulting collection of paths fulfills certain conditions. Most commonly, the condition that we want to satisfy is that no two paths share an edge. In that case, the resulting collection is called a \emph{packing} of plane spanning paths. If every edge of $K_n[S]$ is included in at least one path of the packing, then the packing is called a \emph{decomposition} of $K_n[S]$. Packings and decompositions with various classes of plane graphs, including plane spanning paths, are commonly studied problems in discrete geometry, see \cite{AichholzerEtAl22,Anti2024,BoseHRW06,Dumitrescu2024}. It is known that three plane spanning paths can be packed into $K_n[S]$ for any choice of $S$ \cite{Kindermann2026}, and that there are sets of $n$ points for which at most $\lfloor \frac{n}{3} \rfloor$   plane spanning paths can be packed \cite{Kindermann2026} (in this case, $K_n[S]$ cannot be decomposed into plane spanning paths).  In a different direction, \emph{covering} problems seek to cover or partition the edge set of $K_n[S]$ by a collection of (not necessarily edge-disjoint) geometric subgraphs.
Coverings with various classes of geometric graphs have been studied, see \cite{AraujoDHNU05,DPSS25,Pinchasi2023}.
For any $S$, finding a covering of $K_n[S]$ by $\binom{n}{2}$ plane spanning paths is relatively easy (just show that each edge is contained in one such path); therefore, it is interesting to try to minimize the number of paths used in the covering or to consider further geometric restrictions on the paths in the covering. For example, it follows from results in \cite{AraujoDHNU05} that $O(n^{\frac{3}{2}})$ paths are always sufficient to cover the edges of $K_n[S]$ and authors of \cite{DPSS25} studied coverings by so-called monotone paths.

\begin{figure}
    \centering
    \includegraphics[width=0.5\linewidth]{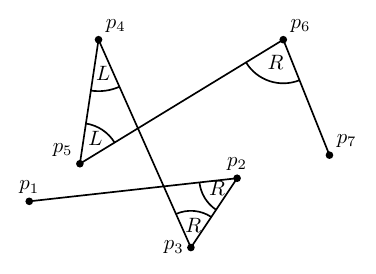}
    \caption{A path $P= (p_1,p_2,\dots,p_7)$ with turning code $w=RRLLR$.}
    \label{fig:example}
\end{figure}

In this paper, we study these problems for paths with a prescribed order of left and right turns along the path. For $1\le i\le n-2$, the path $P=(p_1,\ldots,p_n)$ makes a \emph{left turn} at $p_{i+1}$ if the triple $(p_i,p_{i+1},p_{i+2})$ is oriented counterclockwise, and a \emph{right turn} otherwise.
A \emph{turning code} of a path is the word $w=w_1\dots w_{n-2}\in\{L,R\}^{n-2}$, where $w_i$ specifies the turn at $p_{i+1}$, see Figure~\ref{fig:example}. Thus the codes $LL\dots L$ and $RR\dots R$ correspond to paths turning consistently in one direction, whereas $LRLR\dots$ and $RLRL\dots$ correspond to alternating directions at every turn, we call these paths the \emph{zigzag} paths.
In much of the literature mentioned above, the principal geometric constraint is planarity, a global condition involving intersections of possibly distant edges. Turning codes instead capture local information, namely the orientation of each triple of consecutive vertices.
The two restrictions concern different aspects of the geometry: prescribing a turning code does not, in general, force a spanning path to be plane.
We study paths with a prescribed code, both with and without an additional planarity requirement.

We present results of two types.
First, we study the \emph{frequencies} of turning codes. For a fixed point set $S$ and a word $w\in\{L,R\}^{n-2}$, how many spanning paths on $S$ have code $w$? 
How does this number depend on $w$ and on $S$, and which codes occur most or least frequently? Second, we investigate several covering and decomposition questions. Does every edge of $K_n[S]$ belong to a spanning path with a prescribed code $w$? When $n$ is even, can the edges of $K_n[S]$ be partitioned into $n/2$ spanning paths with code $w$?

The concept of path turning codes has been implicitly studied in the literature before. We give four examples.
First, in the late 90s, Fekete and Woeginger \cite{FeketeW97} studied the existence of a spanning path or a cycle on a point set with angles along the path or a tour coming from a prescribed set $A$. As one of their main results, they show that every set of at least $5$ points in the plane admits a spanning tour for which every angle is positive. Translated to the language of turning codes, this means that every set of at least $5$ points admits a spanning cycle with code $LLL\dots L$. 
Second, in 2002 Arkin, Fekete, Hurtado, Mitchell, Noy, Sacristán, and Sethia \cite{ArkinFHMNSS01} introduced the concept of a \emph{reflexivity} of a point set. The reflexivity of a set $S$ is the minimum number of reflex vertices on any plane spanning cycle on $S$. In other words, it is the minimum number of $R$'s that appear in the turning code of a spanning cycle on $S$. They showed that every set of $n$ points admits a spanning cycle with at most $\lceil n/2\rceil$ reflex vertices, and constructed point sets for which at least $\lfloor n/4\rfloor$ reflex vertices are necessary. The upper bound was subsequently improved to $5n/12+O(1)$ by Ackerman, Aichholzer, and Keszegh~\cite{AckermanAichholzerKeszegh2009}. 
Third, more recently, Dumitrescu, Pach, Saghafian, and Scott \cite{DPSS25} studied the problem of covering the edges of a complete geometric graph $K_n[S]$ using plane spanning paths with additional geometric properties.
Among other things, they showed that plane zigzag paths can always be used to cover the edges of $K_n[S]$.
Lastly, for point sets in convex position, there is a deep relationship between turning codes of paths and \emph{descent} patterns of permutations. In particular, Ramassamy \cite{Ramassamy2018} showed that the number of spanning paths on a set of $n$ points in convex position in the plane with a turning code $w \in \{L,R\}^{n-2}$ is equivalent to the number of permutations with a certain descent pattern $w'$. Since the number of permutations with a given descent pattern is a well studied problem in enumerative combinatorics (see \cite{deBruijn70,Niven68, OEIS}), combining these known results gives us the following.

\begin{theorem}\label{thm:convex}
Let $S$ be a set of $n$ points in convex position.
\begin{enumerate}
  \item The codes $LL\dots L$ and $RR\dots R$ are the most frequent codes on $S$; each of them
        appears 
        $\Theta\left(\frac{n!}{(\pi/2)^n}\right)$  
        times, where $\pi/2\approx 1.57$.
  \item The two zigzag codes are the least frequent codes on $S$; each appears exactly $n$ times.
  \item Every other code appears at least $n(n-2)$ times.
\end{enumerate}

\end{theorem}

For general point sets, the orientations of triples are no longer determined by a single cyclic order, and the interplay between turning codes and the geometry of $S$ is a lot more involved.

\subsection{Preliminaries}\label{sec:definitions}

Throughout, $S = \{s_1,s_2\dots,s_n\}$ is a set of $n\ge 3$ points in general position in the plane. We write $\CH(S)$ for the convex hull of $S$. We call a segment between two vertices of $\CH(S)$ an \emph{edge} of $\CH(S)$. A \emph{spanning path}
$P$ on $S$ is an ordering of the points of $S$, that is,
$P=(p_1,p_2,\dots,p_n)=(s_{\pi_1},s_{\pi_2},\dots,s_{\pi_n})$  for some permutation $\pi$ on $\{1,\dots,n\}$.
We consider spanning paths as directed, so $S$
has exactly $n!$ spanning paths.
We write $\overleftarrow{P} = (p_n,p_{n-1},\dots,p_{1})$ for the reversal of $P$.  A spanning path is \emph{plane} if no two of its edges cross. For
$2\le i\le n-1$, the path turns \emph{left} at $p_i$ if $p_{i+1}$ lies to the left of the directed line
$p_{i-1}p_i$, and \emph{right} otherwise. The \emph{turning code} of the path is the word
$w_1\dots w_{n-2}\in\{L,R\}^{n-2}$, where $w_{i-1}$ records the turn at $p_i$.  The \emph{frequency}
of a code $w$ on $S$ is the number of spanning paths of $S$ with turning code $w$.

\begin{figure}[h]
        \centering
        \includegraphics{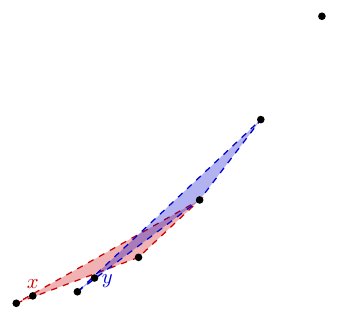}
        \caption{A point set on $8$ points which admits $58$ $R$-zigzags, but only $54$ $L$-zigzags. It consists of points $(i,i^2)$ for $i\in\{0,\dots,5\}$ and the points $x$ and $y$, which are placed close to points $(0,0)$ and $(1,1)$, respectively, inside the shaded triangles. The construction can be extended to arbitrary even $n$ by adding points $(i,i^2)$ for $i\ge 6$.}
\label{fig:zigzag-diff}
    \end{figure}

We call $LRLR\dots$ the \emph{$L$-zigzag} and $RLRL\dots$ the \emph{$R$-zigzag}; together they are
the \emph{zigzag codes}. The \emph{mirror image} of a code $w= w_1w_2\dots w_{n-2}$ is the code $\bar{w} = \bar{w}_{n-2}\bar{w}_{n-1}\dots \bar w_1$ where, for all $i\in\{1,2,\dots,n-2\}$, $\bar w_i =L$ if $w_i = R$ and $\bar w_i = R$ if $w_i = L$.  Note that if a path $P$ has code $w$ then $\overleftarrow{P}$ has code $\bar w$. Let us remark that the frequency of a code and its mirror image is not always the same -- see Figure \ref{fig:zigzag-diff} for a set of $8$ points on which the number of $L$-zigzags and $R$-zigzags is different, even though they are each others mirror images.

\begin{figure}[h]
        \centering
        \includegraphics[page=6]{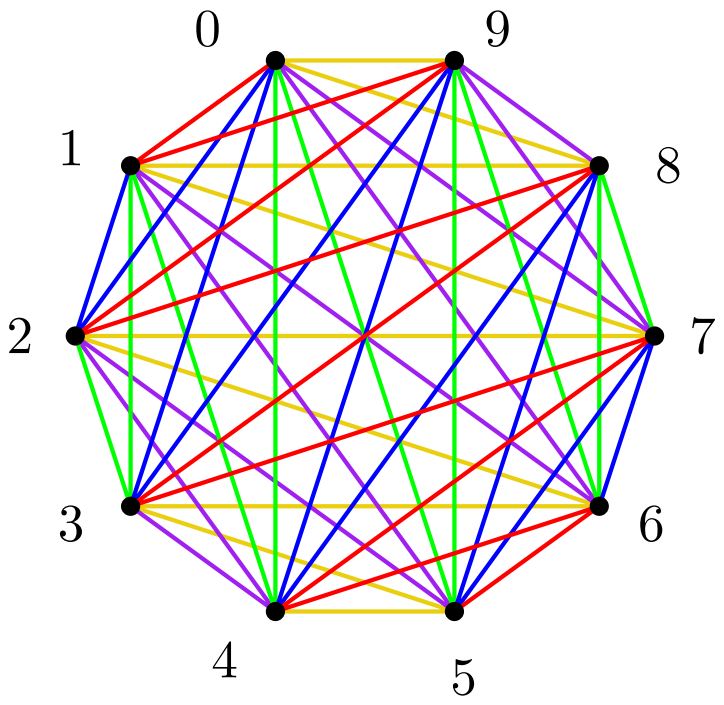}
        \caption{A decomposition of the convex set on $10$ points into $L$-zigzags.}
\label{fig:zigzafdecomp}
    \end{figure}

We say that a code $w$ \emph{covers} $K_n[S]$ if every edge of $K_n[S]$ lies on a spanning path with code $w$. 
For even $n$, a \emph{decomposition} of $K_n[S]$ into paths with code $w$ is a partition of the edge
set of $K_n[S]$ into $n/2$ spanning paths with code $w$.
It is known that for every even $n\ge 4$ the convex set on $n$ points admits a decomposition into $L$-zigzags, see~\cref{fig:zigzafdecomp}.

We now state and prove a lemma which we will repeatedly use in our proofs. 

\begin{lemma}[Peeling lemma]\label{lem:peeling}
    Let $S$ be a set of $n$ points in the plane in general position. Then, for any vertex $v$ of $\CH(S)$, and for any $w \in \{L,R\}^{n-2}$, there is a plane spanning path on $S$ starting at $v$ with code $w$. 
\end{lemma}

\begin{figure}[h]
        \centering
        \includegraphics[page=1]{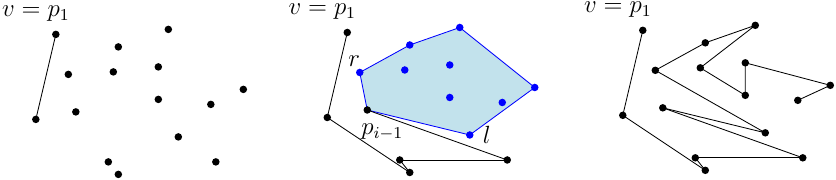}
        \caption{The first (left) and $i^{\text{th}}$ (middle) steps of Lemma~\ref{lem:peeling} and the final path (right), when constructing the code $LLRLRLRRRLLRR$.}
\label{fig:peeling}
    \end{figure}

\begin{proof}
    We construct a path $P= (p_1,p_2,\dots,p_n)$ by first setting $p_1=v$. Then, for every $i\ge 2$ we choose $p_i$ as follows. Let $S_i=S\setminus \{p_1,p_2,\dots, p_{i-1}\}$. Assume that $p_1,p_2,\dots p_{i-1}$ lie outside of  $\CH(S_i)$, that all points of $S_i$ lie on the side of $\overrightarrow{p_{i-2}p_{i-1}}$ corresponding to $w_{i-2}$ (left if $w_{i-2}=L$ and right otherwise), and that path  $(p_1,p_2,\dots,p_{i-1})$ is plane has code $w_1w_2,\dots,w_{i-3}$ note that this is trivially satisfied for $i = 2$ since $p_1$ is a vertex of $\CH(S)$ and the path $(p_1)$ of length $0$ has no turns. Then, let $r$ be the clockwise neighbor of $p_{i-1}$ on $\CH(S_i\cup \{p_{i-1}\})$. Note that, by definition, all points of $S_i\setminus\{r\}$ lie to the right of the line $\overrightarrow{\ell(p_{i-1}r)}$. Similarly, let $l$ be the counterclockwise neighbor of  $p_{i-1}$ on $\CH(S_i)\cup \{p_{i-1}\})$. Again, note that all points of $S_i\setminus\{l\}$ lie to the left of the line $\overrightarrow{\ell(p_{i-1}l)}$. Finally, if  $w_{i-1}=L$ we choose $p_i =l$ and otherwise we choose $p_i=r$. By definition of $r$ and $l$, the resulting path $(p_1,p_2,\dots,p_i)$ is still plane, has code $w_1w_2,\dots,w_{i-3}w_{i-2}$, all the points of $\CH(S_{i+1})$ lie on the side of $\overrightarrow{p_{i-1}p_i}$ corresponding to $w_{i-1}$; and all of its  vertices lie outside of $\CH(S_{i+1})$, as we wanted. Repeating the process $n-1$ times, we obtain the path $P=(p_1,p_2,\dots,p_n)$ with code $w$, as we wanted.  See Figure~\ref{fig:peeling}, for an illustration of the proof. 
\end{proof}

\subsection{Our results}\label{sec:results}

\paragraph*{Frequencies.}

Our first set of results considers the frequencies of turning codes. 
Since every spanning path has exactly one turning code, the frequencies of all $2^{n-2}$ codes sum up to $n!$, and a code appears $n!/2^{n-2}$ times on average. Our first result shows that for any point set, no single code accounts for more than an exponentially small fraction of all spanning paths.

\begin{restatable}{theorem}{upper}\label{thm:upper}
On every set $S$ of $n$ points in general position,
every code $w\in\{L,R\}^{n-2}$ appears at most $O(n!/1.508^n)$ times.
\end{restatable}







 Below this bound, the frequencies can differ considerably depending on both the underlying point set $S$ and the code $w$.  Our next result shows that the code $LL\dots L$ has super-exponential frequency on any set of points in general position.

\begin{restatable}{theorem}{allleft}\label{thm:allleft}
    On every set $S$ of $n$ points in general position,
    the code $LL\dots L$ appears at least $n!/(6+o(1))^n$ times.
\end{restatable}

As our last result about frequencies of turning codes, we show that there are point sets on which all codes appear frequently. 

\begin{restatable}{theorem}{windmill}\label{thm:windmill}


For every $n\geq 7$ there exists a set $S$ of $n$ points in general position where every code $w\in\{L,R\}^{n-2}$ appears at least $n!/(10 +o(1))^n$ times.
\end{restatable}



To sum up, our results on frequencies give the following picture. Average frequency of a code is $n!/2^{n-2}$, so let us say that a code is \emph{common} on $S$ if its frequency is  $\Omega(n!/1.1^n)$, \emph{rare} on $S$ if its frequency is $O(n!/100^n)$, and \emph{average} on $S$ otherwise.
Then, Theorem \ref{thm:upper} implies that no code is ever common, while Theorems \ref{thm:allleft} and Theorem \ref{thm:windmill} imply that $LL\dots L$ is never rare and that on some point sets all codes are average.

\paragraph*{Covering and decomposition.}
We show two main results considering the coverings and decompositions of $K_n[S]$ using spanning paths with prescribed turning code $w$. First, we generalize the result of Dumitrescu, Pach, Saghafian and Scott \cite{DPSS25}, who showed that $K_n[S]$ can be covered by spanning paths, such that the turning code of each path in the covering is either the $L$-zigzag or the $R$-zigzag. 

\begin{restatable}{theorem}{covering}\label{thm:covering}
    For every set $S$ of $n$ points and every code $w\in\{L,R\}^{n-2}$, $w$ covers $K_n[S]$. 
\end{restatable}

Theorem \ref{thm:covering} is proved by showing that for every $w \in \{L,R\}^{n-2}$, every edge $e$ of $K_n[S]$ belongs to at least one path whose turning code is $w$. We note that some natural strengthenings of this statement do not hold. 
For example, one might want to require that $e$ is not only contained in a spanning path with turning code $w$, but that it is the starting edge of such a path.
However, this is not true: for $S$ in convex position, no spanning path with a zigzag code starts with a diagonal edge. 
Even further, it is not even possible to require that a point $v\in S$ should be the starting point of a spanning path with a prescribed turning code. Consider the \emph{wheel set}, that is, the set formed by $n-1$ points which are vertices of a regular $(n-1)$-gon and one point placed roughly in the center of the the $(n-1)$-gon. It is easy to see that no spanning path with either of the zigzag code  starts at the interior point of the wheel set.

Now, we shift our focus to decompositions of $K_n[S]$ into spanning paths with a prescribed code $w$.
Let $s_0,\dots,s_{n-1}$ be points in convex position, labeled in counterclockwise order. The classical zigzag paths
\[
(s_j,\ s_{j+1},\ s_{j-1},\ s_{j+2},\ s_{j-2},\ \dots,\ s_{j+n/2}),\qquad j=0,\dots,n/2-1,
\]
with indices modulo $n$, form a decomposition of $K_n[S]$ into paths with code $LRLR\dots$
We show
that the same paths, after a suitable relabeling of the points, yield a decomposition into paths that
always turn left.

\begin{restatable}{theorem}{convexdecomp}\label{thm:convex-decomp}
    For every even $n\ge 4$, the complete geometric graph on $n$ points in convex position admits a
decomposition into paths with code $LL\dots L$.
\end{restatable}

One may wonder if every code decomposes $K_n[S]$ when $S$ is in convex position. We show that this is not the case. 

\begin{restatable}{proposition}{nondecomp}\label{prop:nondecomp}
     For every even $n\ge 6$ there is a code $w\in \{L,R\}^{n-2}$ such that the complete geometric graph on $n$ points in convex position does not admit a decomposition into paths with code $w$.
\end{restatable}

When $S$ is not in convex position, finding decompositions of $K_n[S]$ becomes substantially harder.
For $n=4$, the set of $4$ points in non-convex position does not admit a decomposition into two spanning paths with a common code.
For $n\in\{6,8\}$, a computer check shows that every point set on $n$ points admits a decomposition into paths with some common code. We discuss this further in Section \ref{sec:conclusions}.

\section{Frequencies}\label{sec:frequencies}

In this section, we consider the frequencies of codes on arbitrary sets. We first prove Theorem~\ref{thm:upper} that establishes an upper bound on the frequency of any code on any point set.  

\upper* 
\begin{proof}
Fix a set $S$ of $n$ points in the plane and a code $w$.
We need to show that $O(n!/1.508^n)$ of the $n!$ spanning paths on $S$ have the code $w$. To illustrate the idea, we first show that the code $w$ occurs $O(n!/1.4^n)$ times on $S$. Then we extend the idea to prove the promised stronger upper bound of $O(n!/1.508^n)$.

For the weaker bound, fix any starting point $s_1\in S$ of the path. Pick the next two points from $S$ arbitrarily, call them $\{s_2,s_3\}$. Since the turns $(s_1,s_2,s_3)$ and $(s_1,s_3,s_2)$ are different (one right, one left), only one of them matches the first entry of $w$. Similarly, assume that we have a path $(s_1,s_2,s_3,\dots, s_{2k+1})$ and consider two other arbitrary points $\{s_{2k+2},s_{2k+3}\}$. Since the turns $(s_{2k+1},s_{2k+2},s_{2k+3})$ and $(s_{2k+1},s_{2k+3},s_{2k+2})$ are different, only one of them matches the $(2k+1)$-st entry of $w$ (and perhaps neither of them matches the $(2k)$-th entry of $w$). Thus, the total number of paths with code $w$ is at most
\[n\cdot \frac{(n-1)(n-2)}2 \cdot \frac{(n-3)(n-4)}{2}\cdots = \frac{n!}{2^{\lfloor (n-1)/2\rfloor}}.
\]
Since $2^{1/2}=\sqrt2>1.4$, we have $\frac{n!}{2^{\lfloor (n-1)/2\rfloor}}=O(n!/1.4^n)$ as claimed.

To prove the stronger bound, we use the following claim that can be checked by computer.
\begin{claim}\label{claim:ub} Let $S$ be any set of 8 points in the plane in general position and let $s_1$, $s_2$ be two of the 8 points. Then, among the $6!$ spanning paths on $S$ that start with $s_1s_2\dots$, each code occurs at most 61 times.
\end{claim}
\begin{claimproof}
    This is a straightforward computer check. There are 3315 order types on 8 points and $8\cdot 7=56$ pairs $(s_1,s_2)$ for each of them. 
\end{claimproof}
We note that equality in \cref{claim:ub} occurs in 171 of the 3315 order types, including the convex 8-gon, and that the relevant codes all end either with $\dots LLLL$ or with $\dots RRRR$.

We use the claim as follows. Build a path by initially fixing $s_1$ and $s_2$, and then adding subsequent points in 6-tuples $\{s_{6k-3},s_{6k-2},\dots,s_{6k+2}\}$. Within each such 6-tuple, at most 61 of the $6!=720$ orderings match the prescribed code $w$. Thus, code $w$ occurs at most
\[n(n-1)\cdot \left(\frac{61}{720}(n-2)(n-3)\dots(n-7)\right)\cdot \left(\frac{61}{720}(n-8)(n-9)\dots(n-13)\right)\dots \le \frac{n!}{\left(\frac{720}{61}\right)^{\lfloor (n-2)/6\rfloor}}
\]
times. Since $\left(\frac{720}{61}\right)^{1/6}>1.508$, the result follows.
\end{proof}

Next, we discuss~\cref{thm:allleft}.

\begin{figure}
    \centering
    \includegraphics[page=3]{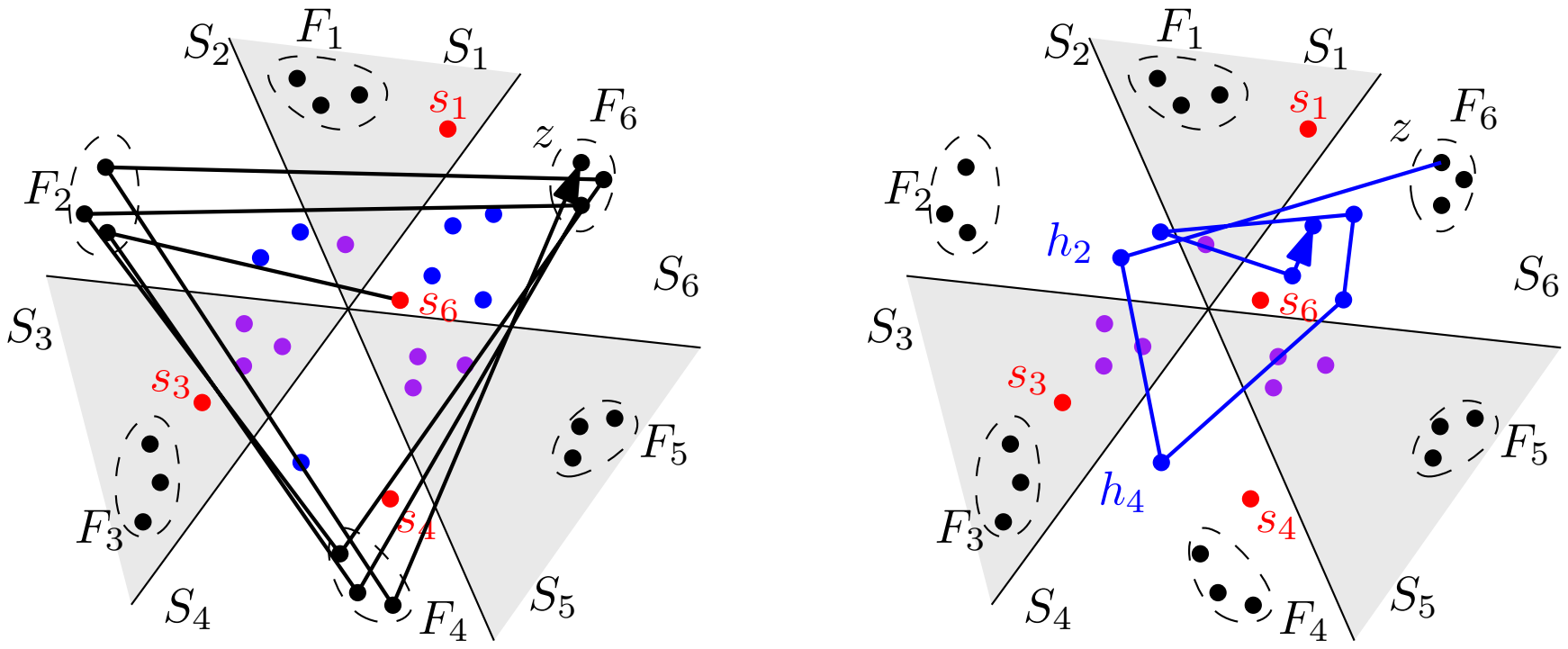}
    \caption{Schematic description of the proof of Theorem \ref{thm:allleft}. The points in each of the $k$ point subsets $F_2,F_4,F_6$ can be visited in any of the $k!$ orders.}
    \label{fig:allleft}
\end{figure}

\allleft*
A natural approach to prove Theorem~\ref{thm:allleft} would be to split the point set
into three sets $A,B,C$ of equal size such that every triangle $abc$ with $a\in A$, $b\in B$, $c\in C$ is
oriented counterclockwise, and then consider all paths that visit the classes in the order $A,B,C,A,B,C,\dots$
Every such path always turns left, and there are many of them, since the points of each class can be
visited in any order. Unfortunately, such a split does not always exist. Instead, we will partition almost all the points into six subsets of equal sizes that form two such triples.
We will then argue that after traversing all points in one triple, we can \textit{jump} to the other triple, and  also that we can handle the few remaining points. See Figure~\ref{fig:allleft} for an illustration of the proof and Appendix~\ref{sec:allleft-apx} for details. 

Before we proceed with the proof of Theorem~\ref{thm:windmill}, we make a little detour. Recall that Theorem~\ref{thm:convex} showed that $LL\dots L$ appears super-exponentially often when $S$ is in convex position. Then, Theorem~\ref{thm:allleft} shows that this super-exponential frequency holds for all point sets. Our next observation aims to complete this picture. It shows that almost all non-zigzag codes appear quadratically often on any point set. 

\begin{lemma}
    On every set $S$ of $n$ points in general position, every non-zigzag code $w\in \{L,R\}^{n-2}$ appears at least $h \binom{n-2}{k}$ times, where $h$ is the number of edges of $\CH(S)$ and $k\in\{1,2,\dots, n-3\}$ is the smallest index such that $w_k=w_{k+1}$. 
\end{lemma}

\begin{proof}
    Let $e=xy$ be an edge of $\CH(S)$. Assume that all points of $S\setminus\{x,y\}$ lie to the left of $\overrightarrow{\ell(xy)}$. Let $S_1$ be any set of $k$ points of $S\setminus\{x,y\}$ and let $S_2 = (S \setminus\{x,y\}) \setminus S_1$. Then, we apply Lemma \ref{lem:peeling} twice. With the first application of Lemma \ref{lem:peeling}, we obtain a spanning path $P_1$ on $S_1\cup \{x\}$ starting at $x$ with code $\bar w_{k-1}, \bar w_{k-2}, \dots, \bar w_1$, With the second application of Lemma \ref{lem:peeling}, we obtain a spanning path $P_2$ on $S_2\cup \{y\}$ starting at $y$ with code $w_{k+2}w_{k+3}\dots w_{n-2}$. Then the concatenation $\overleftarrow{P_1}\circ (x,y) \circ P_2$ has code $w$. Since there are $h$ possible choices of $e$ and $\binom{n-2}{k}$ possible choices of $S_1$ once we choose $e$, we obtain the result. 
\end{proof}

\windmill*

\begin{proof}
Let $P=\{p_1,\ldots,p_5\}$ be defined as in Figure~\ref{fig:windmill} (in particular, every triple
$(p_i,p_j,p_k)$ with $i<j<k$ is oriented clockwise if
$k=5$ and $i\ge2$, and counterclockwise otherwise).
%

%
%
Let $O$, $O'$ be points that lie to the right of all directed lines $p_i,p_j$ with $i<j$, that is, $(p_i,p_j,O)$ and $(p_i,p_j,O')$ have clockwise orientation.
Via exhaustive enumeration (see Appendix~\ref{sec:windmill-apx}), it can be checked that for each 5-letter code there exists a permutation $\pi$ on $\{1,\dots,5\}$ such that the path $(O, p_{\pi_1}, \dots, p_{\pi_5}, O')$ realizes that code. Introduce the point set $Q=\{q_1,\dots,q_5\}$ as a $180^\circ$-rotated copy of $P$ positioned so that
$(q_i,q_j,O)$, $(q_i,q_j,O')$, $(p_i,p_j,q_k)$ and $(q_i,q_j,p_k)$ all have clockwise orientation for all $i<j$ and all $k$, see Figure \ref{fig:windmill}.

\begin{figure}[htb]
\centering
\includegraphics[width=.5\linewidth]{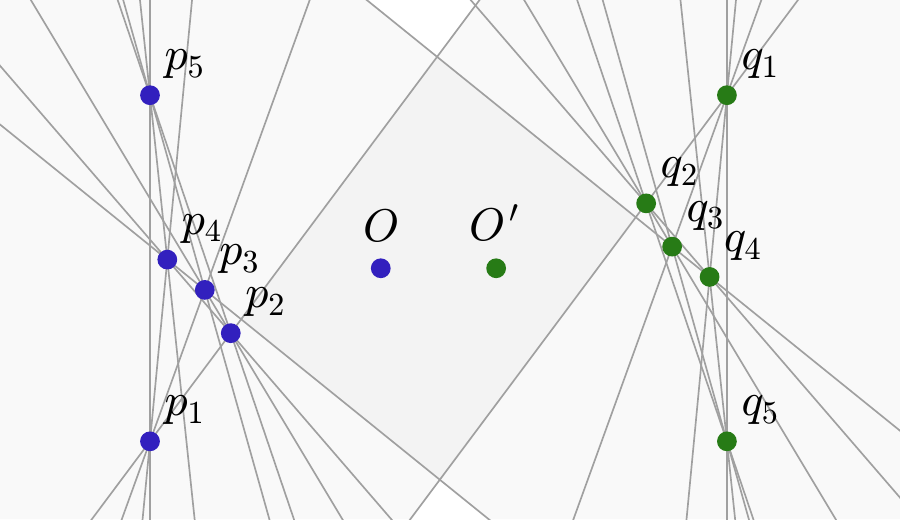}
\hspace*{-2ex}
\includegraphics[width=.5\linewidth]{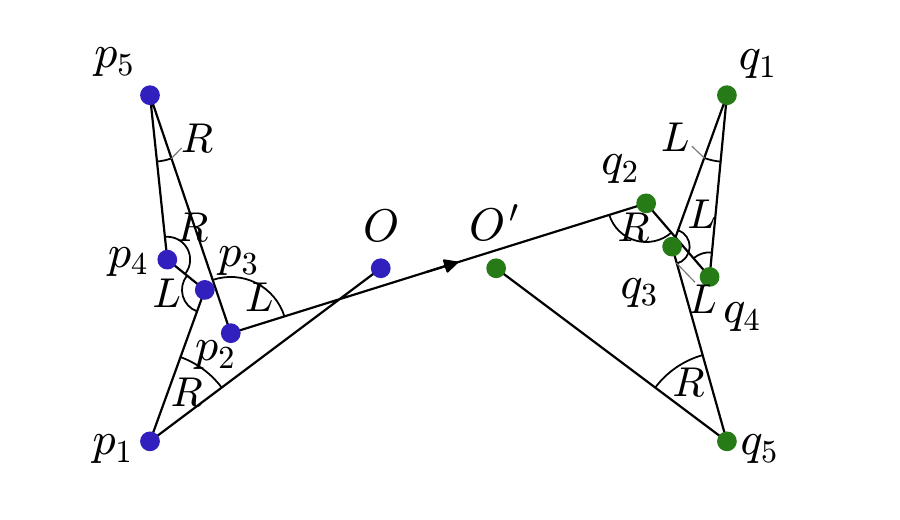}

\caption{
Left: Point set used for the construction.
Right: A path realizing 
$w=RLRRL\,RLLLR$
}\label{fig:windmill}
\end{figure}

 %

First, suppose that $n=m+2$, where $m$ is a multiple of 10.
We construct a point set $S$ where every code $w=w_1w_2\ldots w_m$ of length $m$ appears many times.
To this end, replace each point in $P\uplus Q$ with a cluster of $m/10$ points very close to each other. Formally, the set $S$ consists of $O$, $O'$, and $m/10$ copies of each $p_i$ and each $q_i$, denoted by $p_i^{(l)}$ and $q_i^{(l)}$, respectively, for $1\leq l\leq m/10$. 

We claim that $w$ can be realized on $S$ by proceeding in code blocks of length 5. A possible realizing path starts at $O$, ends at $O'$ and alternates between the $p_i^{(l)}$ and the $q_i^{(l)}$ every 5 turns, utilizing a suitable permutation (from Appendix~\ref{sec:windmill-apx}) for each such block.
More formally, consider a single block $w_{5i-4}\dots w_{5i}$, $1\leq i \leq m/5$. Let $\pi^{(i)}$ be a permutation on $\{1,\dots,5\}$ such that the path $(O, p_{\pi^{(i)}_1}, \dots, p_{\pi^{(i)}_5}, O')$ realizes that block on $P$.
Since, by definition of $S$, all points within a cluster are equivalent with respect to their role for realizing a single block, i.e., $P$, $\{p_1^{(l_1)},\dots ,p_5^{(l_5)}\}$ and $\{q_1^{(l_1)},\dots ,q_5^{(l_{5})}\}$ all share the same order type for all admissible values of $l_1,\dots,l_5$, respectively, all paths $(O,p^{(l_1)}_{\pi^{(i)}_1},\dots, p^{(l_5)}_{\pi^{(i)}_5}, O')$, for odd $i$, and $(O,q^{(l_1)}_{\pi^{(i)}_1},\dots, q^{(l_5)}_{\pi^{(i)}_5}, O')$, for even $i$, also realize $w_i\dots w_{i+5}$ on $S$. 
We obtain the desired path by concatenating these subpaths in order of increasing $i$ into a single path, deleting all occurrences of a subpath $(O',O)$. See Figure~\ref{fig:windmill} for an example of such a realizing path for the code $w=RLRRL\,RLLLR$.

%

%


We now bound the number of paths realizing a given code $w$. Due to the equivalence of points within a cluster, its points can be taken in any of the $(m/10)!$ orders when realizing $w$. Thus there are at least $((m/10)!)^{10}$ paths realizing $w$ on $S$ in total.
Using Stirling's formula $k!=\Theta(k^{1/2}(k/e)^k)$, we obtain
\[
\frac{((m/10)!)^{10}}{m!}
=\Theta\!\left(
\frac{m^5(m/(10e))^m}{m^{1/2}(m/e)^m}
\right)
=\Theta\!\left(\frac{m^{9/2}}{10^m}\right).
\]
Consequently, every code $w$ is realized by
$\Omega\!\left(m^{9/2}m!/10^m\right)
=\Omega\!\left(n^{5/2}n!/10^n\right)$
spanning paths.

It remains to argue for arbitrary $n$. Write $n=m+2+r$, where $m$ is a multiple of 10 and $r\in\{0,1,\dots,9\}$.
We take the set $S$ as before, except that we add $r$ extra points in a cluster close to $O'$, call those points $o^{(1)},\dots,o^{(r)}$.
After building the path as before, ending with $q_iq_jO'$. Since $q_j$ is on the convex hull of $\{q_j, O', o^{(1)},\dots,o^{(r)}\}$, instead of adding the last segment $q_jO'$, we can use \cref{lem:peeling} to extend the path to a spanning path on $S$ while realizing the required code.
Arguing as before, each code is realized by at least $((m/10)!)^{10}=\Omega(m^{9/2}m!/10^m)=\Omega(n^{9/2-2-r}n!/10^n)$ paths, which is at least $n!/(10+o(1))^n$ as claimed.
\end{proof}


\section{Covering and Decomposition}\label{sec:covering}

In this section we consider coverings and decompositions of complete geometric graphs by spanning paths with a prescribed code. First, we prove Theorem \ref{thm:covering} which states that every code can be used to cover every point set (proofs of some claims are deferred to Appendix~\ref{sec:covering-apx}).

\covering*

\begin{proof}
    Let us fix an edge $s_1s_2$ of $K_n[S]$ and a code $w\in \{L,R\}^{n-2}$. We now divide the proof into several claims. We first consider the case where ${s_1s_2}$ is an edge of $\CH(S)$. 

\begin{claim}\label{claim:CHedge}
If $s_1s_2$ is an edge of $\CH(S)$, then there is a spanning path on $S$ with code $w$ which contains $s_1s_2$.
\end{claim}
\begin{claimproof}
    Assume that the first letter of $w$ is $L$; otherwise, the proof is symmetric. Without loss of generality, all of the points of $S$ lie to the left of $\overrightarrow{\ell(s_1s_2)}$. We apply Lemma~\ref{lem:peeling} and obtain a path $P'$ on $S\setminus\{s_1\}$ starting at $s_2$ with code $w_2w_3\dots w_{n-2}$. Then, the concatenation $(s_1,s_2)\circ P'$ satisfies the claim.
\end{claimproof}

From now on, we assume that $s_1s_2$ is not an edge of $\CH(S)$. Let $k$ be the number of points of $S$ lying to the left of $\overrightarrow{\ell(s_1s_2)}$ and let $k'=n-2-k$. We assume without  losing generality, that $k\le k'$.


\begin{claim}\label{claim:LRLcover}
    If $w_{k}\neq w_{k+1}$, then $s_1s_2$ is contained in a spanning path $P$ with code $w$.
\end{claim}
\begin{claimproof}
     We assume that $w_k=L$ and $w_{k+1}=R$; otherwise, the proof is symmetric. Let $S_1$ be the subset of $S$ containing the points of $S$ lying to the left of $\overrightarrow{\ell(s_1s_2)}$ together with $s_1$ and let $S_2=S\setminus S_1$. Then, we apply Lemma~\ref{lem:peeling} twice. With the first application of Lemma~\ref{lem:peeling}, we obtain a path $P_1$ on $S_1$ starting at $s_1$ with code $\bar w_{k-1}\bar w_{k-2}\dots \bar w_1$. Note that then $\overleftarrow{P_1}$ has code $w_1w_2\dots w_{k-1}$. With the second application of Lemma~\ref{lem:peeling}, we obtain a path $P_2$ on $S_2$ starting at $s_2$ with code $w_{k+2} w_{k+3}\dots w_{n-2}$. Then, by the choice of $S_1,S_2$, the concatenation $\overleftarrow{P}_1 \circ (s_1,s_2)\circ P_2$ satisfies the claim, see Figure~\ref{fig:LRLcovering}. 
\end{claimproof}

    \begin{figure}[h]
        \centering
        \includegraphics[page=2]{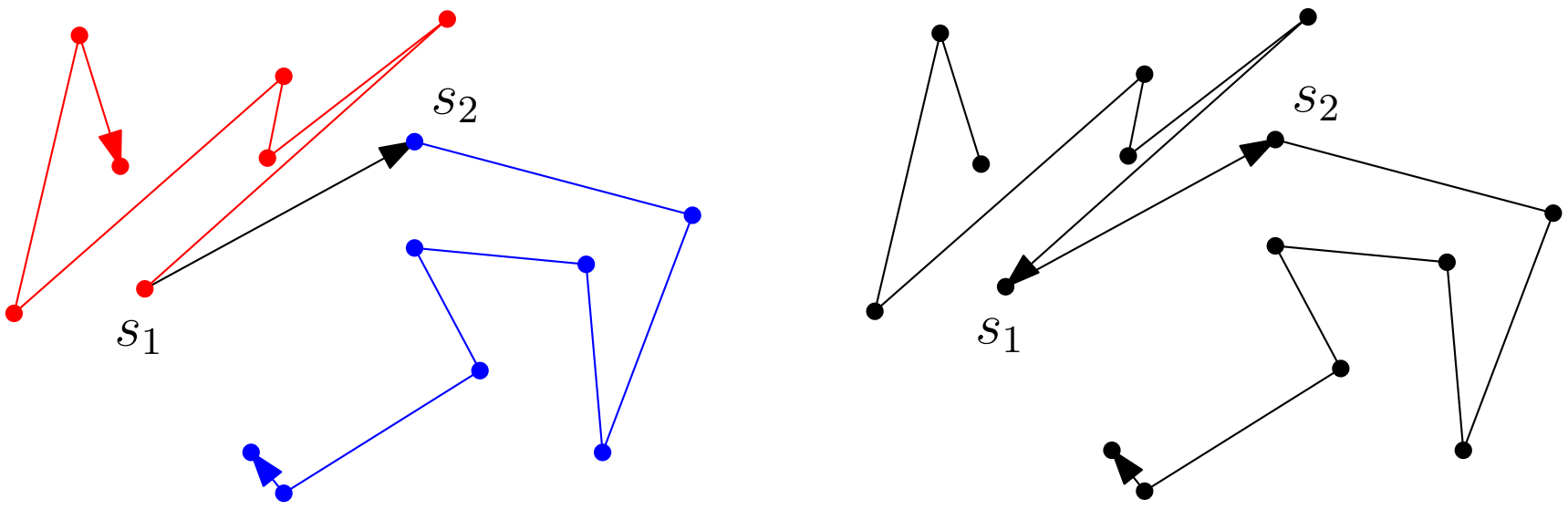}
        \caption{The construction from Claim~\ref{claim:LRLcover} for the code $LLRLRLRRRLLRR$, including edge $s_1s_2$. Set $S_1$ is red and $S_2$ is blue.}
\label{fig:LRLcovering}
    \end{figure}

\begin{restatable}{claim}{inner}\label{claim:inner}
    Let $t\in \{1,2,\dots,n-4\}$ be such that $w_{t+1}=w_{t+2}$. If $\min\{k,k'\}\ge t+1$, then $s_1s_2$ is contained in a spanning path $P$ with code $w$. 
\end{restatable}

\begin{claimproof} 
    We assume that $w_{t+1}=w_{t+2}=L$; otherwise, the argument is symmetric. We first find four points $u,v,c,d \in S$ satisfying the following: \begin{enumerate}
        \item The path $(u,v,c,d)$ contains the edge $s_1s_2$.
        \item  The code of $(u,v,c,d)$ is $w_tL$.
        \item Every point of $S\setminus \{u,v,c,d\}$ lies to the left of $\overrightarrow{\ell(cd)}$.
        \item If $w_{t-1}=L$ (resp. $R$) At least $t-1$ points of $S\setminus \{u,v,c,d\}$ lie on left (resp. right) side of $\overrightarrow{\ell(uv)}$. 
    \end{enumerate}

    Assuming that we have found $u,v,c,d$, we construct the path as follows. If $w_{t-1}=L$ (resp.\ $R$), let $X\subset S\setminus \{u,v,c,d\}$ be a set of $t-1$ points lying to the left (resp.\ right) of $\overrightarrow{\ell(uv)}$. Applying Lemma~\ref{lem:peeling}, we obtain a spanning path $P_X$ on $X\cup\{u\}$ starting at $u$  which has code $\bar{w}_{t-2}\bar{w}_{t-3}\dots \bar{w}_1$. Now, let $Y = S \setminus (X \cup \{u,v,c\})$, note that $d$ is a vertex of $\CH(Y)$. We again apply Lemma~\ref{lem:peeling} to obtain a spanning path $P_Y$ on $Y$ starting at $d$ which has code $w_{t+3},w_{t+4}\dots w_{n-2}$. Then the concatenation $\overleftarrow{P_X}\circ (u,v,c,d) \circ P_Y$ has code $w_1w_2\dots w_{t-2}w_{t-1}w_tLLw_{t+3}w_{t+4}\dots w_{n-2} = w$. See Figure~\ref{fig:coveringscheme} (left and middle) for an illustration of the construction. What remains now is to show that such a choice of $u,v,c,d$ always exists. This is shown in Appendix~\ref{sec:covering-apx}, see the remaining panel of Figure \ref{fig:coveringscheme} for an illustration.
    \end{claimproof}



    \begin{figure}[h]
        \centering
        \includegraphics[page=3]{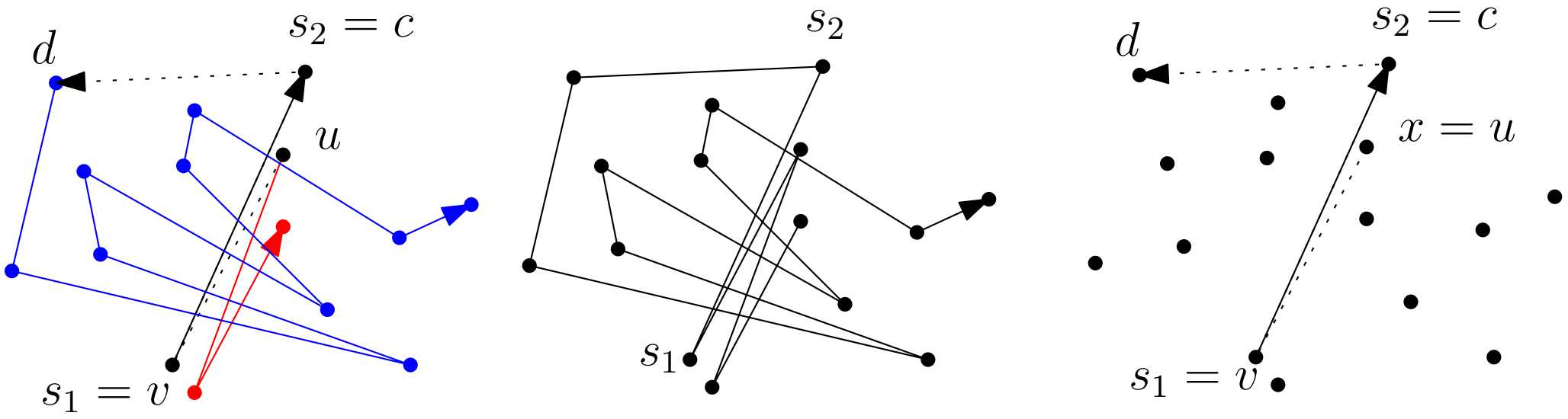}
        \caption{On the left and middle, the construction from Claim~\ref{claim:inner} for the code $RLRLLLLRRLRRL$. Set $X$ is red, set $Y$ is blue. On the right, an example of finding $(u,v,c,d)$ when $s_2$ is a vertex on the convex hull.}
\label{fig:coveringscheme}
    \end{figure}

The proof of the following claim can also be found in the Appendix~\ref{sec:covering-apx}.

\begin{restatable}{claim}{onepoint}\label{claim:onepoint}
    Suppose that $k=1$, and that $w_1=w_2$, then $s_1s_2$ is contained in a spanning path with code $w$. 
\end{restatable}

Finally, we are ready to prove the full theorem. Recall that we assume that $s_1s_2$ is not an edge of $\CH(S)$, hence $\min\{k,k'\}>0$.
If there exists some $t\ge1 $ such that $w_{t+1}=w_{t+2}$ and $\min\{k,k'\}\ge t+1$, then the existence of $P$ follows from Claim~\ref{claim:inner}. Assume that no such $t$ exists. If $k=1$, then the existence of $P$ follows from Claim~\ref{claim:onepoint} if $w_1=w_2$, and from Claim \ref{claim:LRLcover} if $w_1\neq w_2$. If $k\ge 2$, then $w_k\neq w_{k+1}$ and the result follows from Claim~\ref{claim:LRLcover}.
\end{proof}


We now switch our focus to decompositions of complete geometric graphs into spanning paths with a given code $w$.
Recall that since $K_n$ has $\frac12n(n-1)$ edges and a spanning path has $n-1$ edges, decompositions can only exist when $n$ is even.
Our goal is to prove the following theorem.

\convexdecomp*

\begin{figure}[h!]
        \centering
        \includegraphics[page=5]{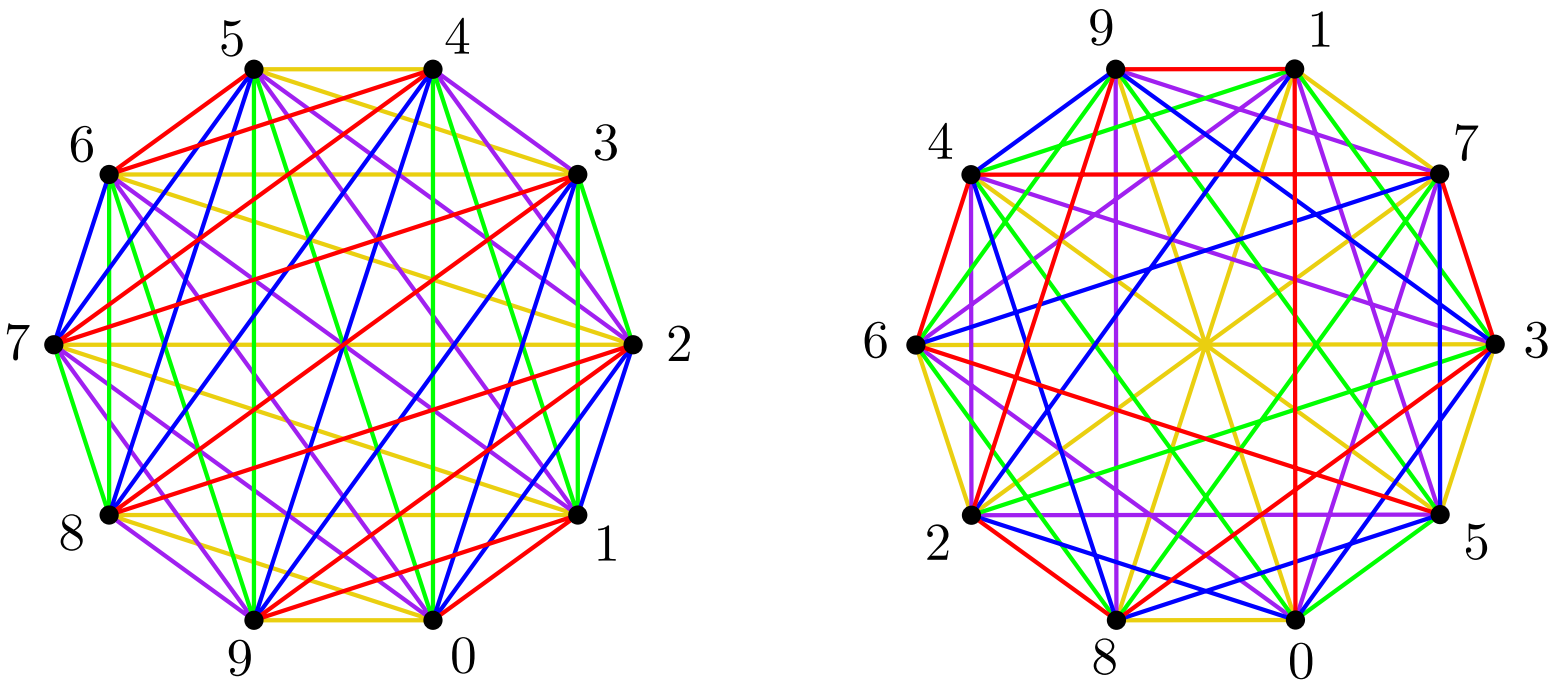}
        \caption{On the left, a decomposition of a convex set $S$ on 10 points into $L$-zigzags. On the right, a decomposition into paths with code $LLLLLLLL$ corresponding to the permutation $(0,4,8,2,6,1,7,3,9,5).$ 
        }
\label{fig:decomp}
    \end{figure}

Recall from the introduction that the convex point set on $n=2m\ge 4$ points admits a decomposition into $L$-zigzags.
The idea is to prove that one can shuffle the points so that each $L$-zigzag instead becomes a path with code $LL\dots L$, see Figure~\ref{fig:decomp} for an example.

\begin{proof}

Let $n=2m$ be even, and let $S=\{s_0,\dots,s_{2m-1}\}$ be a set of $2m$ points in convex position. Without loss of generality, suppose that $s_0s_1\dots s_{2m-1}$ is a regular $2m$-gon with vertices labeled counterclockwise, and that $s_{2m-1}s_0$ is its bottom horizontal edge. 
We consider indices mod $2m$.

To each point $s_i$ we assign its \emph{level} $\ell_i=\min\{i,2m-1-i\}$. Each level corresponds to a horizontal line, numbered $0,1,\dots,m-1$ from the bottom. Note that each level has one point with an odd index and one point with an even index.

Next, we decompose $K_n[S]$ into $L$-zigzags starting at points $s_0,\dots,s_{m-1}$.
That is, for each $i\in\{0,1,\dots,m-1\}$, we consider the $L$-zigzag
\[ (s_i,\, s_{i+1},s_{i-1},\, s_{i+2},s_{i-2},\, \dots,\, s_{i+m}).
\]
We say that an edge $s_is_j$ is \emph{odd} if $i+j$ is odd, and \emph{even} if $i+j$ is even.
Note that in each $L$-zigzag, the edges alternate between being odd and even, starting with odd.
Moreover, in our $L$-zigzags each even edge goes down (to a point at a strictly lower level), while each odd edge either goes up or it stays on the same level.

We are ready to define the permutation $\pi$. Let $\pi(i)=m\cdot i-\ell_i\pmod{2m}$.
That is, we have
\[ \pi(i)=\begin{cases}
-\ell_i &\text{if $i$ is even,}\\
m-\ell_i &\text{if $i$ is odd}.
\end{cases}
\]
Note that $\pi$ is indeed a permutation: The points with even indices (one at each level $0,1,\dots,m-1$) land at positions $0,-1,\dots,-(m-1)$, while the points with odd indices (also one at each level $0,1,\dots,m-1$) land at the remaining positions $m,m-1,\dots,1$.

Now imagine that we move each point $s_i$ into a position previously occupied by a point $s_{\pi(i)}$. Suppose that $s_i\to s_j$ is a directed edge in one of our $L$-zigzags.

We compute $\pi(j)-\pi(i)$. By definition, we have
\[ \pi(j)-\pi(i) = m(j-i) - (\ell_j-\ell_i)\pmod{2m},
\]
so in particular:
\begin{itemize}
\item If $s_is_j$ is an even edge, then $j-i$ is even, so $m(j-i)=0\pmod{2m}$ and $\pi(j)-\pi(i) = -(\ell_j-\ell_i) \pmod{2m}$. But in our $L$-zigzags, even edges go down, so $\ell_j-\ell_i\in\{-1,\dots,-(m-1)\}$. This yields $\pi(j)-\pi(i)\in\{1,2,\dots,m-1\}$.
\item If $s_is_j$ is an odd edge, then $j-i$ is odd, so $\pi(j)-\pi(i) = m-(\ell_j-\ell_i) \pmod{2m}$. But in our $L$-zigzags, odd edges go up or stay on the same level, so $\ell_j-\ell_i\in\{0,1,\dots,m-1\}$. This yields $\pi(j)-\pi(i)\in\{1,2,\dots,m\}$.
\end{itemize}

Thus, after the movement, every two consecutive edges of an $L$-zigzag (one even, one odd) go in the counterclockwise direction by at least $1+1=2$ positions and by at most $(m-1)+m=2m-1<2m$ positions.
Therefore, the turn between them is a left turn. This decomposition is depicted in Figure \ref{fig:decomp}.
\end{proof}

\begin{figure}[h]
        \centering
        \includegraphics[page=7]{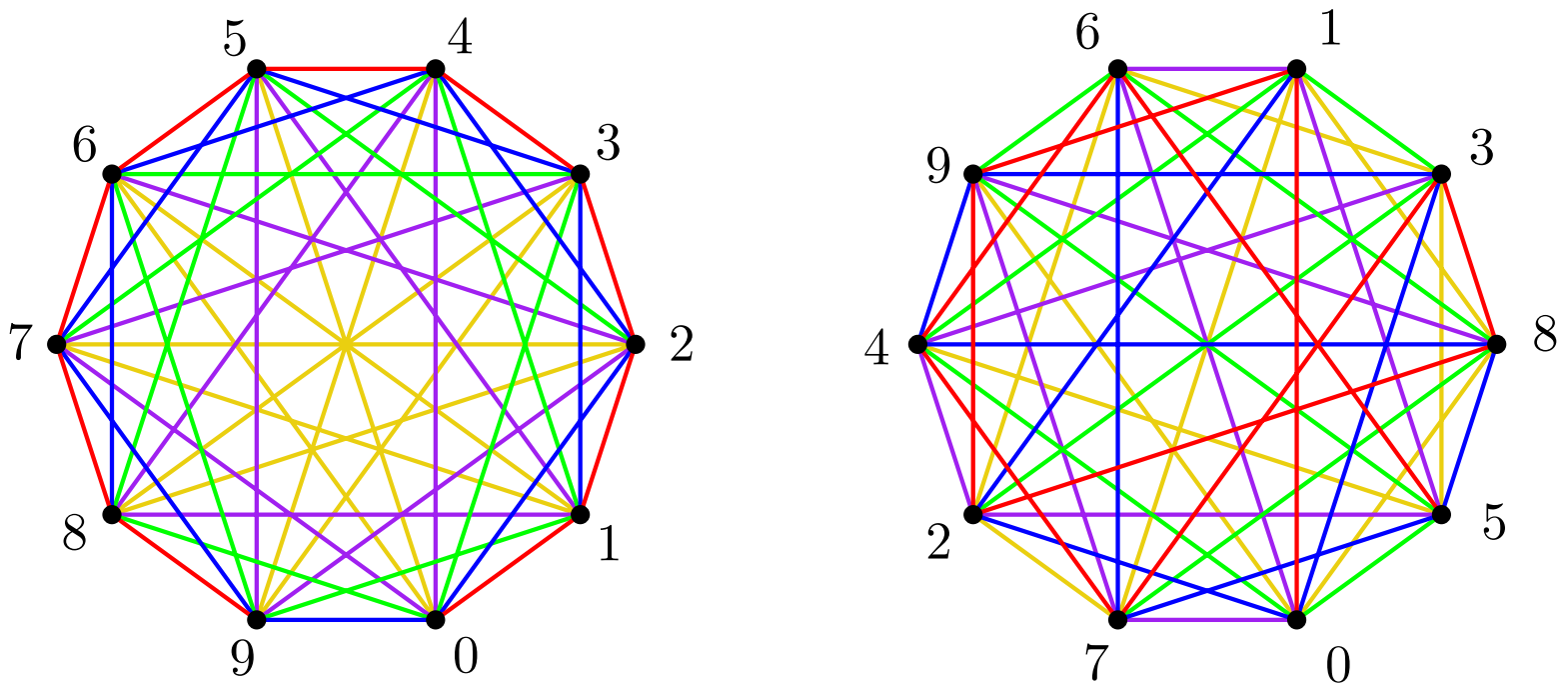}
        \caption{On the left, a decomposition of the convex set on $10$ points into paths with code $LLLLLLLL$, which does not correspond to any permutation of a zigzag decomposition. On the right, a decomposition into paths with code $LLLLLRRR$ corresponding to the permutation $(0,4,8,3,7,1,5,9,2,6)$.}
\label{fig:decompNotPerm}
    \end{figure}

We remark that certain other permutations yield decompositions into spanning paths with a different common code, see the right panel of~\cref{fig:decompNotPerm} for an example. However, an arbitrary permutation does not necessarily yield a decomposition into paths with a common code, and there exist decompositions into paths with a common code that are not obtained from the $L$-zigzag decomposition by permuting the points, see the left panel of~\cref{fig:decompNotPerm} for an example.

Lastly, we discuss Proposition \ref{prop:nondecomp} which states that some codes cannot decompose the convex point set.

\nondecomp*

In fact, we can show that one such code is $w=LL\, RL\, RL\dots RL$, for every even $n\ge 6$.
Arguing by contradiction, the idea is to find two consecutive points $s_i$, $s_{i+1}$ such that $s_i$ is a start of a path and $s_{i+1}$ is an end of a path. The contradiction is then obtained locally, by analyzing the interplay between the ``short'' segments on $\{s_{i-2},\dots,s_{i+3}\}$.
See Appendix~\ref{sec:nondecomp-apx} for details.

\section{Conclusions and Open Problems}\label{sec:conclusions}

In this paper we introduced the concept of a path turning code of a spanning path, and we studied enumeration as well as covering and decomposition problems for paths with a prescribed path turning code. Our work introduces many open questions, we highlight some of them here. We also pose several conjectures, all of which we checked computationally for small point sets, using the order-type database of Aichholzer \cite{pointsetdatabase}.

\subparagraph*{Least and most frequent codes.} In view of our results presented in Section \ref{sec:frequencies}, a pattern seems to emerge. In particular, for a code $w\in\{L,R\}^{n-2}$, the number of changes between letters $L$ and $R$ in $w$ is seemingly strongly correlated to the number of spanning paths that have spanning code $w$. In particular, it seems that the codes with fewer such changes occur far more frequently than the codes that have many such changes. Moreover, this seems to be largely independent of the underlying point set $S$. 

One intuitive explanation for this phenomenon comes from
the following argument.
First, a simple check yields that for both possible point sets on $4$ points, the codes $LL$ and $RR$ each appear at least as often as the codes $LR$ and $RL$, and that for a set of $4$ points in convex position this inequality is strict.
Now take $n\ge 5$ and fix two consecutive positions $i$, $i+1$ in a code.
The pair $(w_i,w_{i+1})$ of letters that occur in the code is determined solely by the 4-tuple $(p_i,p_{i+1},p_{i+2},p_{i+3})$ of points visited by the path. Thus, summing over all such 4-tuples, we find that (``locally'') at any pair of consecutive positions $(i,i+1)$, bigrams $LL$ and $RR$ occur more frequently than bigrams $LR$, $RL$.
(The inequality is strict for $n\ge 5$, since every such point set contains at least one convex $4$-gon.)
This suggests that codes with few changes of direction are also (``globally'') more frequent than codes with many
changes. Based on this, we pose the following two conjectures.

\begin{conjecture}\label{conj:least}
For every set $S$ of points in general position, the $L$-zigzag or the $R$-zigzag is a least frequent
code on $S$.
\end{conjecture}

\begin{conjecture}\label{conj:most}
For every set $S$ of $n\ge 5$ points in general position, $LL\dots L$ and $RR\dots R$ are the most
frequent codes on $S$, and every other code is strictly less frequent.
\end{conjecture}

As the average frequency is $n!/2^{n-2}$, \cref{conj:most} implies that $LL\dots L$ appears at least
$n!/2^{n-2}$ times on every point set, whereas \cref{thm:allleft} gives $n!/(6+o(1))^n$. Already
improving the base $6$ towards $2$ would be interesting

\subparagraph{Algorithms for enumeration of paths with a prescribed code.}

Every code is realized on every point set (\cref{lem:peeling}), and in convex position all frequencies
can be computed in polynomial time via descent classes. We do not know whether computing the frequency
of a given code on a given point set is \#P-hard, even for the code $LL\dots L$.  In a different direction, Eppstein \cite{eppstein23} proved that plane spanning paths on a set $S$ can be enumerated in output-polynomial time. It would be worthwhile to explore if similar arguments can be used to obtain an output-polynomial algorithm for enumeration of spanning paths with a prescribed turning code.

\subparagraph*{Coverings by fewer paths.}

From the proof of Theorem \ref{thm:covering}, one can conclude that for any $S$ and any $w\in\{L,R\}^{n-2}$, there is a covering of $K_n[S]$ by $\binom{n}{2}$ spanning paths with code $w$ (we use one path for each edge). It is clear that this is not tight, as one can trivially eliminate $n-2$ paths from the covering, by choosing one path, and removing the additional paths used to cover its edges. However, this trivial improvement still leaves a quadratic number of paths. We believe that this can be further improved. 

\begin{conjecture}\label{conj:covering}
    For any set $S$ of $n$ points in general position and any code $w\in \{L,R\}^{n-2}$, there is a covering of $K_{n}[S]$ by $o(n^2)$ spanning paths with code $w$. 
\end{conjecture}

A positive answer to Conjecture \ref{conj:covering} would imply a positive answer to a question of Dumitrescu, Pach, Saghafian and Scott \cite{DPSS25} concerning the size of coverings by zigzag paths.

\subparagraph*{Which codes can be used to decompose $K_n[S]$?} As shown by 
Proposition \ref{prop:nondecomp}, not all codes decompose the complete convex-geometric graph. It would be interesting to extend our results, and ideally characterize those codes that do decompose the complete convex-geometric graph. Let us mention that our computational results show that this property is related to the number of changes between characters $L$ and $R$ in $w$. More concretely, it seems that (with the exception of the zigzag codes), the codes that have too many changes between consecutive letters do not decompose the complete convex-geometric graph.

When $S$ is not in convex position, it is not even clear if there is always some code $w\in\{L,R\}^{n-2}$ that decomposes $K_n[S]$. As mentioned before, the set of $4$ points in non-convex position cannot be decomposed by any code. We conjecture that this is an outlier. 

\begin{conjecture}\label{conj:alldecomposable}
    For every sufficiently large even $n$ and for every set $S$ on $n$ points in general position, there is a code $w$ that decomposes $K_n[S]$. 
\end{conjecture}

Let us note that for every set $S$ of $8$ points in general position, the code $LL\dots L$ decomposes $K_8[S]$, but this does not hold for all sets of $6$ points. Towards proving Conjecture~ \ref{conj:alldecomposable}, the first natural step would be to check if, for $n\ge 10$ there are any point sets such that $K_n[S]$ cannot be decomposed by $LL\dots L$.

\section{Acknowledgments}
This research was initiated at European Research Week on Geometric Graphs 2026. We thank the participants of the workshop for creating a pleasant working atmosphere.

\bibliography{refs}

\paragraph*{AI Statement.}
Theorems \ref{thm:allleft} and \ref{thm:convex-decomp} were proved via collaboration of the authors with ChatGPT 5.6-Sol and Claude Opus 5.5. In particular, our process was the following: the authors supplied proof ideas to ChatGPT/Claude to see if it could finish them into proofs; then ChatGPT/Claude produced proofs that used the ideas, but in an unnatural or overly complicated way. The authors then simplified and rewrote the proofs into the versions presented in the paper. The authors claim full responsibility for the mathematical correctness of all statements.

\appendix
\section{Proof of Theorem~\ref{thm:allleft}}\label{sec:allleft-apx}

\allleft*
\begin{proof}
Suppose $n\ge 18$. By Ceder's discrete version~\cite{Ceder} of a theorem of Buck and Buck~\cite{BuckBuck49}, there are three
concurrent lines not passing through any point of $S$ whose six open sectors contain at least $n/6-1$ points each.
Label the sectors $S_1,\dots,S_6$ in counterclockwise order.
First, for each $i\in\{1,\dots,6\}$ fix a subset of $k=n/6-3\ge 0$ points in sector $S_i$ and denote it by $F_i$.
This leaves at least 2  points in each sector.
Then, for $i\in\{1,3,4,6\}$, take a single point $s_i$ in $S_i\setminus F_i$ (those points will take care of the ``jump'').
Finally, collect the remaining points from the odd-numbered sectors $S_1$, $S_3$, $S_5$ into a set $R_o$ and the remaining points from the even-numbered sectors into a set $R_e$. Note that $R_o\cup R_e$ contains at least one point in each sector. See the left part of Figure \ref{fig:allleft1}.

We start with the jump. 
The quadrilateral $s_1s_3s_4s_6$ has at most one non-convex angle, so without loss of generality, both $(s_1,s_3,s_4)$ and $(s_3,s_4,s_6)$ are convex, so they are left turns. Therefore the path $(s_1,s_3,s_4,s_6)$ has code $LL$. 

\begin{figure}
    \centering
    \includegraphics[page=2]{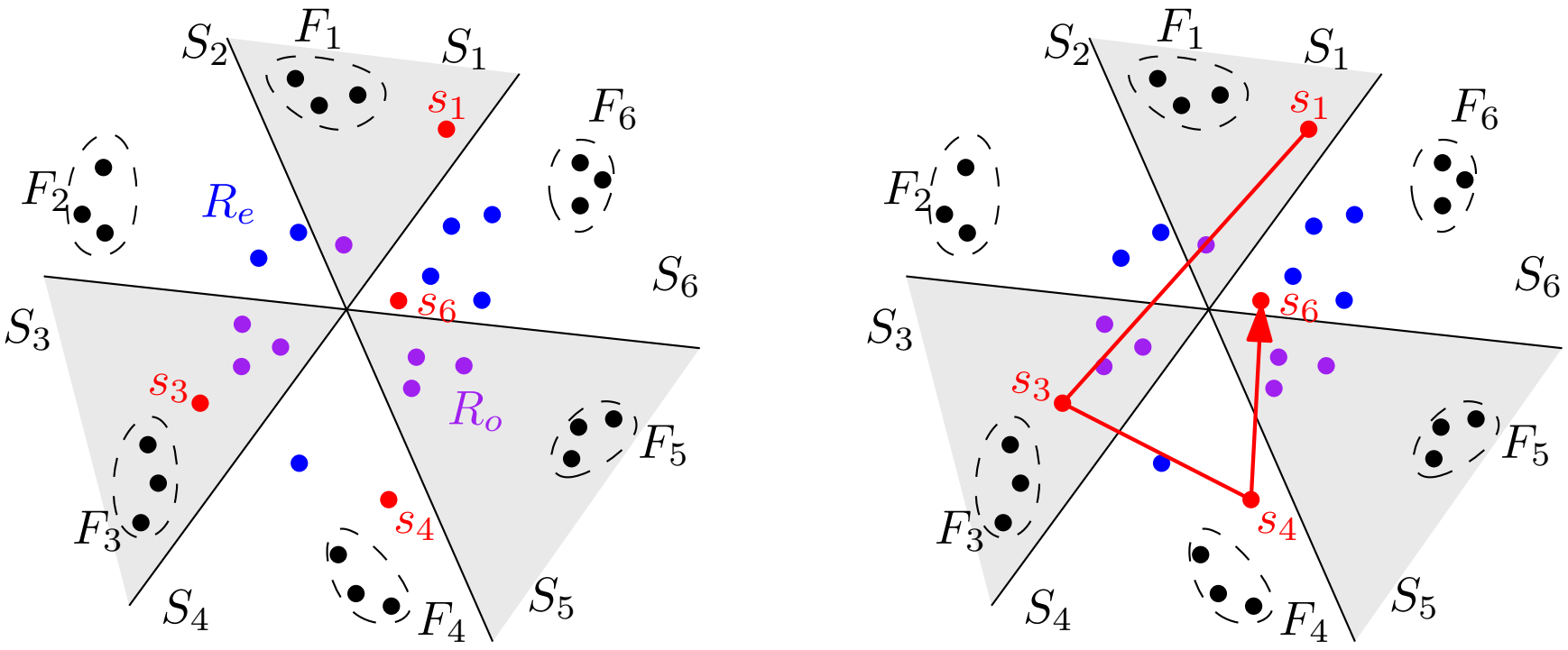}
    \caption{On the left, decomposition of $S$ from the proof of Theorem \ref{thm:allleft}. On the right, the path $(s_1,s_3,s_4,s_6)$ with code $LL$.}
    \label{fig:allleft1}
\end{figure}
Also, the sets $F_2,F_4$ and $F_6$ form a \emph{good triple} of $k$-point sets, in a sense that any triangle $f_2f_4f_6$ with $f_2\in F_2$, $f_4\in F_4$, $f_6\in F_6$ is oriented counterclockwise. Therefore, any path $P$ that starts $(s_1,s_3,s_4,s_6)$ and then continues visiting the classes $F_2$, $F_4$, $F_6$ in cyclic order contains only left turns. We do $k$ such cycles until we reach a point $z\in F_6$ after just exhausting the sets $F_2$, $F_4$, and $F_6$; see the left part of Figure \ref{fig:allleft2}.

\begin{figure}
    \centering
    \includegraphics[page=3]{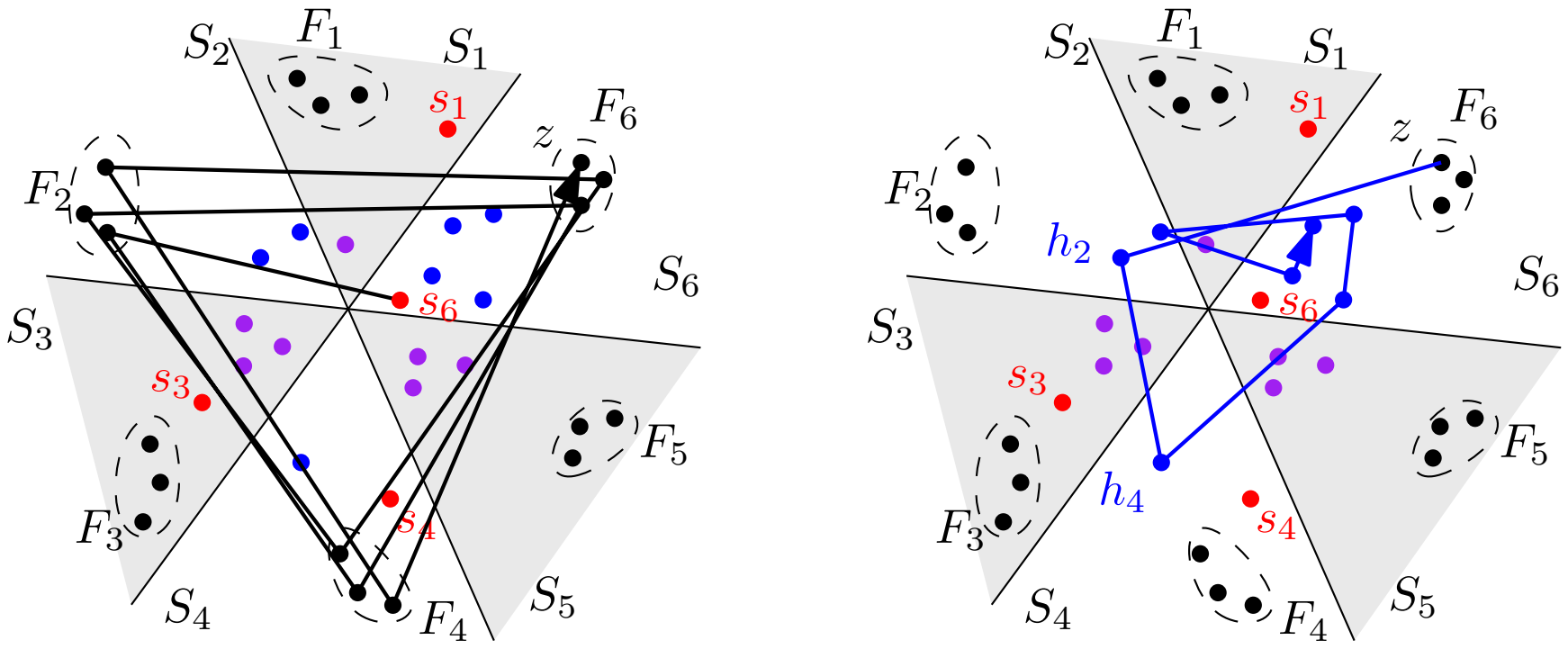}
    \caption{Construction of the path in the proof of Theorem \ref{thm:allleft}.} 
    \label{fig:allleft2}
\end{figure}
Now consider the set $R_e$.
It intersects all sectors $S_2$, $S_4$, $S_6$, so its convex hull has at least one vertex in each of them, and thus it contains an edge $h_2h_4$ with $h_2\in S_2$ and $h_4\in S_4$. Thus, we can continue from $z$ to $h_2$, then to $h_4$, and then apply Lemma \ref{lem:peeling} to a set $R_e\setminus\{h_2\}$ to extend the path to span $R_e$ too, while always turning left, see the right part of Figure \ref{fig:allleft2}.

For points in odd-numbered sectors we build the path in reverse, starting from the jump $(s_6,s_4,s_3,s_1)$, then exhausting the sets $F_5$, $F_3$, $F_1$, then taking care of the remaining points starting with an edge $h_5h_3$ of the convex hull of $R_o$.

In total, for each $F_i$ we are free to order its $k$ points arbitrarily, so this yields at least $(k!)^6$ paths with code $LL\dots L$. Since $(k!)^6\ge (6k)!/6^{6k}$ and
 $6k\ge 6\cdot(n/6-3)=n-18$, we get
 \[(k!)^6 \ge \frac{(n-18)!}{6^{n-18}} \ge \frac{n!}{(n/6)^{18}\cdot 6^n} = \frac{n!}{(6+o(1))^n} \]
which completes the proof.
\end{proof}

\section{Additional Details for the Proof of Theorem~\ref{thm:windmill}\label{sec:windmill-apx}}
Let $P'=P\uplus\{O,O'\}$ be the point set that was defined in the proof of Theorem~\ref{thm:windmill}. Table~\ref{tab:windmill} lists all 5-letter codes and their realizations on $P'$. It can be checked by exhaustive search, that there is no set of four points that can realize every 4-letter code. Also, the set $P$ is not unique; there are several sets of 5 points that realize every 5-letter code. 


\begin{table}[hbtp]
\begin{tabular}{ll}
Code & Realizing Paths\\
LLLLL&          $Op_3p_1p_2p_5p_4O'$, $Op_4p_1p_2p_5p_3O'$, $Op_5p_1p_3p_4p_2O'$, $Op_5p_4p_2p_3p_1O'$\\
LLLLR&          $Op_3p_2p_5p_1p_4O'$, $Op_4p_2p_5p_1p_3O'$, $Op_4p_3p_5p_1p_2O'$, $Op_5p_1p_2p_3p_4O'$\\
LLLRL&          $Op_3p_2p_5p_4p_1O'$, $Op_4p_1p_3p_5p_2O'$, $Op_4p_2p_5p_3p_1O'$, $Op_5p_1p_2p_4p_3O'$\\
LLLRR&          $Op_3p_1p_2p_4p_5O'$, $Op_4p_1p_2p_3p_5O'$, $Op_4p_2p_3p_1p_5O'$\\
LLRLL&          $Op_4p_2p_3p_5p_1O'$, $Op_5p_3p_2p_4p_1O'$\\
LLRLR&          $Op_4p_1p_3p_2p_5O'$, $Op_5p_1p_4p_2p_3O'$, $Op_5p_4p_3p_1p_2O'$\\
LLRRL&          $Op_4p_3p_5p_2p_1O'$, $Op_5p_1p_4p_3p_2O'$, $Op_5p_4p_3p_2p_1O'$\\
LLRRR&          $Op_5p_1p_3p_2p_4O'$, $Op_5p_3p_2p_1p_4O'$, $Op_5p_4p_2p_1p_3O'$\\
LRLLL&          $Op_2p_1p_3p_5p_4O'$, $Op_4p_3p_2p_5p_1O'$, $Op_5p_2p_3p_4p_1O'$\\
LRLLR&          $Op_4p_3p_1p_2p_5O'$, $Op_5p_2p_4p_1p_3O'$, $Op_5p_3p_1p_2p_4O'$, $Op_5p_3p_4p_1p_2O'$, $Op_5p_4p_1p_2p_3O'$\\
LRLRL&          $Op_2p_1p_4p_5p_3O'$, $Op_3p_1p_4p_5p_2O'$, $Op_5p_3p_4p_2p_1O'$, $Op_5p_4p_1p_3p_2O'$\\
LRLRR&          $Op_2p_1p_3p_4p_5O'$, $Op_3p_2p_4p_1p_5O'$, $Op_5p_2p_3p_1p_4O'$\\
LRRLL&          $Op_2p_1p_5p_4p_3O'$, $Op_3p_1p_5p_4p_2O'$, $Op_3p_2p_4p_5p_1O'$, $Op_4p_1p_5p_3p_2O'$\\
LRRLR&          $Op_2p_1p_4p_3p_5O'$, $Op_3p_1p_4p_2p_5O'$, $Op_3p_2p_1p_4p_5O'$, $Op_4p_2p_1p_3p_5O'$, $Op_5p_2p_1p_3p_4O'$\\
LRRRL&          $Op_3p_2p_1p_5p_4O'$, $Op_4p_2p_1p_5p_3O'$, $Op_4p_3p_1p_5p_2O'$, $Op_5p_2p_1p_4p_3O'$, $Op_5p_2p_4p_3p_1O'$, $Op_5p_3p_1p_4p_2O'$\\
LRRRR&          $Op_2p_1p_5p_3p_4O'$, $Op_3p_1p_5p_2p_4O'$, $Op_4p_1p_5p_2p_3O'$, $Op_4p_3p_2p_1p_5O'$\\
RLLLL&          $Op_1p_2p_5p_4p_3O'$, $Op_1p_3p_5p_4p_2O'$, $Op_3p_4p_2p_5p_1O'$\\
RLLLR&          $Op_1p_3p_4p_2p_5O'$, $Op_2p_4p_1p_3p_5O'$, $Op_2p_5p_1p_3p_4O'$, $Op_3p_4p_1p_2p_5O'$, $Op_3p_5p_1p_2p_4O'$, $Op_4p_5p_1p_2p_3O'$\\
RLLRL&          $Op_2p_5p_1p_4p_3O'$, $Op_2p_5p_4p_3p_1O'$, $Op_3p_5p_1p_4p_2O'$, $Op_3p_5p_4p_2p_1O'$, $Op_4p_5p_1p_3p_2O'$\\
RLLRR&          $Op_1p_2p_3p_4p_5O'$, $Op_1p_2p_5p_3p_4O'$, $Op_2p_3p_4p_1p_5O'$\\
RLRLL&          $Op_1p_2p_3p_5p_4O'$, $Op_1p_4p_5p_3p_2O'$, $Op_2p_3p_4p_5p_1O'$, $Op_2p_5p_3p_4p_1O'$\\
RLRLR&         $Op_1p_2p_4p_3p_5O'$, $Op_2p_3p_1p_4p_5O'$, $Op_2p_5p_4p_1p_3O'$, $Op_3p_5p_4p_1p_2O'$\\
RLRRL&          $Op_1p_2p_4p_5p_3O'$, $Op_1p_3p_4p_5p_2O'$, $Op_2p_3p_1p_5p_4O'$, $Op_2p_4p_1p_5p_3O'$, $Op_3p_4p_1p_5p_2O'$\\
RLRRR&          $Op_1p_3p_5p_2p_4O'$, $Op_1p_4p_5p_2p_3O'$, $Op_2p_5p_3p_1p_4O'$, $Op_3p_4p_2p_1p_5O'$\\
RRLLL&          $Op_1p_3p_2p_5p_4O'$, $Op_1p_4p_2p_5p_3O'$, $Op_2p_4p_3p_5p_1O'$\\
RRLLR&          $Op_1p_5p_4p_2p_3O'$, $Op_2p_3p_5p_1p_4O'$, $Op_2p_4p_5p_1p_3O'$, $Op_3p_4p_5p_1p_2O'$\\
RRLRL&          $Op_1p_4p_3p_5p_2O'$, $Op_1p_5p_4p_3p_2O'$, $Op_2p_3p_5p_4p_1O'$, $Op_4p_5p_3p_2p_1O'$\\
RRLRR&          $Op_1p_4p_2p_3p_5O'$, $Op_1p_5p_3p_2p_4O'$\\
RRRLL&          $Op_1p_5p_3p_4p_2O'$, $Op_3p_5p_2p_4p_1O'$, $Op_4p_5p_2p_3p_1O'$\\
RRRLR&          $Op_1p_4p_3p_2p_5O'$, $Op_1p_5p_2p_3p_4O'$, $Op_4p_5p_3p_1p_2O'$\\
RRRRL&          $Op_1p_5p_2p_4p_3O'$, $Op_2p_4p_5p_3p_1O'$, $Op_3p_4p_5p_2p_1O'$\\
RRRRR&          $Op_1p_3p_2p_4p_5O'$, $Op_2p_4p_3p_1p_5O'$, $Op_3p_5p_2p_1p_4O'$, $Op_4p_5p_2p_1p_3O'$
\end{tabular}
\caption{All 5-letter codes and their realizing paths on the point set from the proof of Theorem~\ref{thm:windmill}.}
\label{tab:windmill}
\end{table}

\section{Additional Details for the Proof of Theorem~\ref{thm:covering}}\label{sec:covering-apx}
\inner*
\begin{claimproof} 
    We assume that $w_{t+1}=w_{t+2}=L$; otherwise, the argument is symmetric. We first find four points $u,v,c,d \in S$ satisfying the following: \begin{enumerate}
        \item The path $(u,v,c,d)$ contains the edge $s_1s_2$.
        \item  The code of $(u,v,c,d)$ is $w_tL$.
        \item Every point of $S\setminus \{u,v,c,d\}$ lies to the left of $\overrightarrow{\ell(cd)}$.
        \item If $w_{t-1}=L$ (resp. $R$) At least $t-1$ points of $S\setminus \{u,v,c,d\}$ lie on left (resp. right) side of $\overrightarrow{\ell(uv)}$. 
    \end{enumerate}

    Assuming that we have found $u,v,c,d$, we construct the path as follows. If $w_{t-1}=L$ (resp.\ $R$), let $X\subset S\setminus \{u,v,c,d\}$ be a set of $t-1$ points lying to the left (resp.\ right) of $\overrightarrow{\ell(uv)}$. Applying Lemma~\ref{lem:peeling}, we obtain a spanning path $P_X$ on $X\cup\{u\}$ starting at $u$  which has code $\bar{w}_{t-2}\bar{w}_{t-3}\dots \bar{w}_1$. Now, let $Y = S \setminus (X \cup \{u,v,c\})$, note that $d$ is a vertex of $\CH(Y)$. We again apply Lemma~\ref{lem:peeling} to obtain a spanning path $P_Y$ on $Y$ starting at $d$ which has code $w_{t+3},w_{t+4}\dots w_{n-2}$. Then the concatenation $\overleftarrow{P_X}\circ (u,v,c,d) \circ P_Y$ has code $w_1w_2\dots w_{t-2}w_{t-1}w_tLLw_{t+3}w_{t+4}\dots w_{n-2} = w$. See Figure~\ref{fig:coveringscheme} (left) for an illustration of the construction. What remains now is to show that such a choice of $u,v,c,d$ always exists.
    
      First, assume that both $s_1$ and $s_2$ are interior points of $S$. If $w_t=R$ (resp. $L$), let $c$ be some vertex of $\CH(S)$ lying to the right (resp. left) of $\overrightarrow{\ell(s_1s_2)}$ and let $d$ be the counterclockwise neighbor of $c$ on $\CH(S)$. Lastly, we choose $u=s_1$ and $v=s_2$. By construction, $(s_1,s_2,c,d)$ has code $RL$ (resp. $LL$), and contains the edge $s_1s_2$, so the first and second condition are satisfied. The third condition is satisfied since $c,d$ are vertices of $\CH(S)$ and $d$ is the counterclockwise neighbor of $c$ on $\CH(S)$. 
      The fourth condition is satisfied by the assumption of the claim.

    Now, assume without loss of generality that $s_2$ is a vertex of $\CH(S)$ ($s_1$ may or may not be one). Let $d$ be the counterclockwise neighbor of $s_2$ on $\CH(S)$. Note that $d\neq s_1$ since we assume that $s_1s_2$ is not an edge of $\CH(S)$. Let $S'$ be the set of points of $S\setminus\{d\}$ lying to the right (resp.\ left) of $\overrightarrow{\ell(s_1s_2)}$ if $w_t=R$ (resp.\ $L$); since $\min\{k,k'\}\ge t+1$, we have $|S'|\ge t$. Order the points of $S'$ by angle around $s_1$. As $S'$ lies in an open half-plane bounded by a line through $s_1$, the first and the last point in this order have all other points of $S'$ on opposite sides of their line through $s_1$. Hence, we can choose $x\in S'$ such that all points of $S'\setminus\{x\}$ lie to the left (resp.\ right) of $\overrightarrow{\ell(xs_1)}$ if $w_{t-1}=L$ (resp.\ $R$); if $t=1$, let $x\in S'$ be arbitrary. See Figure~\ref{fig:coveringscheme} (right). Now, set $(u,v,c,d) = (x,s_1,s_2,d)$. The path $(x,s_1,s_2,d)$ contains $s_1s_2$, it turns $w_t$ at $s_1$ since $x\in S'$, and it turns left at $s_2$ since $s_1$ lies to the left of $\overrightarrow{\ell(s_2d)}$. All points of $S\setminus\{x,s_1,s_2,d\}$ lie to the left of $\overrightarrow{\ell(s_2d)}$, as $s_2d$ is an edge of $\CH(S)$. Finally, the $|S'|-1\ge t-1$ points of $S'\setminus\{x\}$ lie on the side of $\overrightarrow{\ell(xs_1)}$ required by the fourth condition. This finishes the proof of the claim.  
\end{claimproof}

\onepoint*
\begin{claimproof}
    We assume that $w_1=w_2=L$; otherwise, the proof is symmetric. Let $x$ be the unique point of $S$ that lies to the left of $\overrightarrow{\ell(s_1s_2)}$. Now we distinguish four cases. 

    First, assume that $w_3=L$. If at least one of $s_1,s_2$ is a vertex of $\CH(S)$, say $s_2$. Then, let $c$ be the counterclockwise neighbor of $s_2$ on $\CH(S)$. Then $(s_1,s_2,c)$ has code $L$ and all of the points of $S\setminus\{s_1,s_2,c\}$ lie to the left of $\overrightarrow{\ell(s_2c)}$. We apply Lemma~\ref{lem:peeling} to obtain a path $P'$ on $S\setminus\{s_1,s_2\}$ starting at $c$ with code $w_3w_4w_5\dots w_{n-2}$. Then, the concatenation $(s_1,s_2,c)\circ P'$ satisfies the claim. 

Otherwise, if both $s_1,s_2$ are interior points of $S$, let $y$ be the counterclockwise neighbor of $x$ on $\CH(S)$. We apply Lemma~\ref{lem:peeling} to obtain a path $P'$ on $S\setminus \{s_1,s_2,x\}$ starting at $y$ with code $w_4\dots w_{n-2}$. Then, the concatenation $(s_1,s_2,x,y)\circ P'$ satisfies the claim. 

Now, assume that $w_3 = R$. Let $S'=S\setminus\{s_1,s_2,x\}$. If there is a point $y$ lying to the left of $\overrightarrow{\ell(xs_1)}$, then the path $(y,x,s_1,s_2)$ has code $LL$ and all of the points of $S'\setminus\{y\}$ lie to the right of $\overrightarrow{\ell(s_1s_2)}$. We apply Lemma~\ref{lem:peeling} to obtain a path $P'$ on $S\setminus\{y,x,s_1\}$ starting at $s_2$ with code $w_4w_5\dots w_{n-2}$. Then, the concatenation $(y,x,s_1,s_2)\circ P'$ satisfies the claim. 

Lastly, if $w_3=R$ and all of the points of $S'$ lie to the right of $\overrightarrow{\ell(xs_1)}$, let $y$ be a vertex of $\CH(S')$ such that all points of $S\setminus\{x,s_1,s_2,y\}$ lie to the right of $\overrightarrow{xy}$. Then, the path $(s_1,s_2,x,y)$ has code $LL$. We apply Lemma~\ref{lem:peeling} to obtain a  spanning path $P'$ on $S'$ starting at $y$ with code $w_4w_5\dots w_{n-2}$. Then, the concatenation $(s_1,s_2,x,y)\circ P'$ satisfies the claim.   
\end{claimproof}

\section{Proof of Proposition \ref{prop:nondecomp}}\label{sec:nondecomp-apx}

\nondecomp*
\begin{proof}
We show that for even $n\ge 6$, the complete geometric graph on $n$ points in convex position does not admit a decomposition into paths with code $LL\, RL\, RL\dots RL$.

Fix an even integer $n\ge 6$. Without loss of generality, $S$ is the set of vertices of a regular $n$-gon, labeled $s_1s_2\dots s_n$ in counterclockwise (ccw) order. We define the \textit{length} of a segment $s_is_j$ as $\min\{|j-i|,n-|j-i|\}$.

For contradiction, suppose there exists a decomposition into paths with a code $w=LL\,RL\dots RL$. We will focus on segments of length $1$ and $2$.

Note that each path $P$ with code $w$ consists of $n-1$ directed segments and it is uniquely determined by its first directed segment -- indeed, the rest of the path is an $L$-zigzag on a convex set with 1 fewer points and a prescribed starting point, and that is unique. We distinguish three cases based on the length $\ell$ of this first segment $s_is_j$, see \cref{fig:almost-zigzags-1}:

\begin{figure}[h!]
\includegraphics[width=\linewidth]{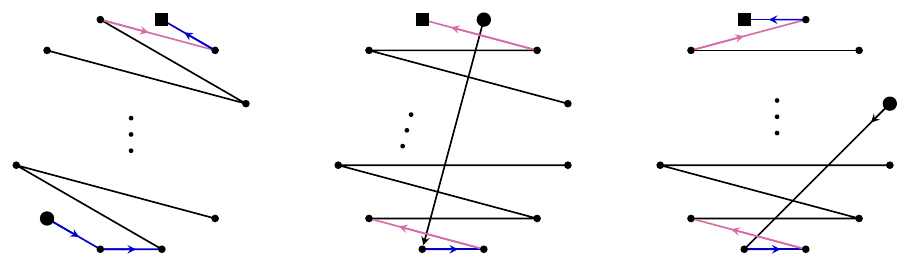}
\caption{
Start is a circle, end is a square. Length-1 segments are blue, length-2 segments are pink. Cases correspond to the first segment having length 1 (type I) or $n/2$ (type II) or otherwise (type III). Length-1 segments may only occur at positions 1, 2, $n-1$ (always ccw). Length-2 segments may only occur at positions 1 (cw or ccw), 3 (cw), $n-2$ (cw), $n-1$ (ccw).
}\label{fig:almost-zigzags-1}
\end{figure}

\begin{itemize}
  \item $\ell=1$ (type I): Then $j=i+1\pmod n$, else the first turn can't be left. Then the length-1 segments in $P$ occur at positions 1, 2, and $n-1$, all counterclockwise (ccw), and length-2 segment occurs only at position $n-2$ clockwise (cw).
  \item $\ell=n/2$ (type II): Then there is a unique length-1 segment at position 2 (ccw) and two length-2 segments at positions 3 (cw) and $n-1$ (ccw).
  \item otherwise (type III): Then there are two length-1 segments at positions 2 and $n-1$ (both ccw), a length-2 segment at position 3 (cw), another length-2 segment at position $n-2$ (cw) unless $j=i+n/2-1\pmod n$, and possibly another length-2 segment at position 1 --- either cw if $j=i-2$ or ccw if $j=i+2\pmod n$.
\end{itemize}

To summarize, length-1 segments may only occur at positions 1, 2, $n-1$ (always ccw), and length-2 segments may only occur at positions 1 (cw or ccw), 3 (cw), $n-2$ (cw), $n-1$ (ccw).

Note that each point is connected to an odd number of other points, so each point must be a start or an end of some path in the decomposition, and since there are precisely $n/2$ paths, each point is either a start or an end.
Going ccw, there must be a start followed immediately by an end, wlog $s_3$ is a start of some path, and $s_4$ is an end of a (possibly different) path $P$. We will get contradiction from looking at length-1 and length-2 segments on points $s_1$, $s_2$, $s_3$, $s_4$, $s_5$, $s_6$.

First, if $P$ is type II, then it starts at $s_3$ and the situation looks like in \cref{fig:almost-zigzags-2}. Take a path $Q\ne P$ that covers the length-1 segment $s_3s_4$. Then in $Q$, segment $s_3s_4$ can't occur at position 1 (as two different paths $P$ and $Q$ would both start at $s_3$), and it can't occur at position $n-1$ (two paths would end at $s_4$), so it occurs at position 2. If the first segment of $Q$ is different from $s_2s_3$, then its third segment is $s_4s_2$ and $s_4s_2$ gets covered by both $P$ and $Q$, contradiction. If the first segment of $Q$ is $s_2s_3$ then $Q$ continues $s_2s_3s_4s_1s_5\dots$, so $s_1s_5$ is covered twice, contradiction.

\begin{figure}[h!]
\includegraphics[width=\linewidth]{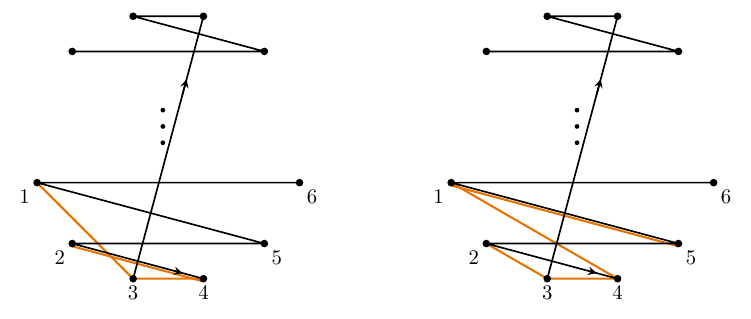}
\caption{If a path $P$ (black) starts at $s_3$ and ends at $s_4$, then it overlaps with a path $Q$ that includes $s_3s_4$.
}\label{fig:almost-zigzags-2}
\end{figure}

So suppose otherwise, that is, suppose that $P$ is type I or III, so it ends with $s_3s_4$, and before that it has either $s_5s_3$ or $s_6s_3$ (see \cref{fig:almost-zigzags-2}). We look at a path $Q$ that covers the length-2 edge $s_2s_4$.
We have 5 cases for which position $s_2s_4$ could be along $Q$:

\begin{figure}[h!]
\includegraphics[width=\linewidth]{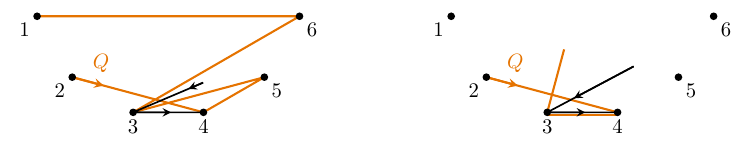}
\caption{If a path $P$ (black) ends with $s_3s_4$, then it overlaps with a path $Q$ that includes $s_2s_4$.
}\label{fig:almost-zigzags-3}
\end{figure}

\begin{itemize}
  \item position 1 (cw): Then $s_4$ is a start of $Q$ and an end of $P$, contradiction.
  \item position 1 (ccw): Then $Q$ goes $s_2s_4s_5s_3s_6\dots$, so it covers both $s_5s_3$ and $s_6s_3$, so it overlaps with $P$, contradiction
  \item position 3 (cw): Then just before $s_4s_2$ the path $Q$ includes $s_3s_4$, and there it overlaps with $P$, contradiction.
  \item position $n-2$ (cw): Then $Q$ ends at $s_3$, contradiction with $s_3$ being a start of a path.
  \item position $n-1$ (ccw): Then $Q\ne P$ are two paths that end at $s_4$, contradiction.
\end{itemize}
This completes the proof. \end{proof}

\end{document}